\documentclass[11pt]{article}
\usepackage{amsmath}
\usepackage{amsthm}
\usepackage{epstopdf}
\usepackage{amssymb,enumerate}
\usepackage{mathrsfs}
\usepackage{calligra}
\usepackage{graphicx}
\usepackage{latexsym}
\usepackage{indentfirst}

\usepackage{cite}
\usepackage[hidelinks]{hyperref}
\usepackage{booktabs}
\usepackage{subcaption}
\usepackage{float}
\usepackage{placeins}

\newtheorem{thm}{Theorem}[section]

\newtheorem{theorem}[thm]{Theorem}
\newtheorem{lemma}[thm]{Lemma}

\newtheorem{remark}[thm]{Remark}

\newtheorem{proposition}{Proposition}

\makeatletter

\newcommand{\Rmnum}[1]
{\expandafter\@slowromancap\romannumeral#1@}
\makeatother
\numberwithin{equation}{section}
\numberwithin{figure}{section}
\allowdisplaybreaks[4]
\begin{document}
\title {Stability Analysis of Stochastic Coupled SIRI Model with Lévy Noise on Networks}
\author{Wenxi Yi,\,\,\,Ji Shu\thanks{Corresponding author. \textit{E-mail addresses}: shuji@sicnu.edu.cn(J. Shu)
		},\,\,\,\,Ping Hang,\,\,\,Yuxin Yang\small\\
	\textit{School of Mathematical Sciences, Sichuan Normal University, Chengdu 610066, PR China}\small}

\date{}
\maketitle
 {\begin{center}
\begin{minipage}{6.0in}
{\textbf{Abstract:} This paper investigates a class of stochastic coupled SIRI epidemic models with Lévy noise on complex networks. Both white noise and Lévy noise are incorporated into the network. By exploiting graph theory and Lyapunov stability theory, sufficient conditions are established for the p-th moment exponential stability and stochastic stability of the disease-free equilibrium of the system. Finally, numerical simulations are presented to validate the theoretical results. These numerical observations are consistent with the theoretical results.}
\end{minipage}
\end{center}}

\section{Introduction}
	
     Mathematical modeling is one of the important tools for investigating the transmission mechanisms and dynamical behaviors of infectious diseases, and it has been widely used to analyze the spread of infectious diseases \cite{CC-2002,CS-2004}. Compartmental models are widely used to study epidemics by dividing the population into groups such as susceptible, infected, and removed individuals. The ﬁrst complete mathematical model was introduced
     by Kermack and Mckendrick\cite{KM-1927}. Based on this work, many researchers have investigated the spread of infectious diseases in a population by compartmental models such as SIS, SIR, SIRS, SEIR or SVIS, see for instance \cite{AM-1979,OTS-1988,DGM-2007,CCM-2019,LOK-2019,TBV-2005}. In addition, numerous mathematical models \cite{LYZ-2011,LWL-2015,DZ-2007,WLP-2016,Xu-2014} have been developed to study the effects of relapse mechanisms on the dynamical behaviors of infectious diseases. Tudor\cite{Tudor-1990} first proposed an SIRI epidemic model with a relapse mechanism, which can be applied to the study of infectious diseases such as tuberculosis, pseudorabies in swine, and herpes\cite{SG-1990,Blower-2004}. A deterministic SIRI disease can be modeled as follows
     	\begin{equation}
     	\label{eq:model}
     	\left\{
     	\begin{aligned}
     		\dot{S}(t)&=b-\mu S(t)-\beta S(t)I(t),\\
     		\dot{I}(t)&=\beta S(t)I(t)-(\mu+\gamma)I(t)+\delta R(t),\\
     		\dot{R}(t)&=\gamma I(t)-(\mu+\delta)R(t),
     	\end{aligned}
     	\right.
     \end{equation}
     where $S(t)$, $I(t)$, and $R(t)$ denote the numbers of susceptible, infected, and recovered individuals at time $t$, respectively. The parameter $b$ represents the recruitment rate, $\mu$ is the natural death rate, $\beta$ is the disease transmission rate, $\gamma$ is the recovery rate of infected individuals, and $\delta$ is the relapse rate of recovered individuals. Moreover, $b,\beta,\mu,\gamma,\delta$ are all positive constants. The deterministic model (1.1) has been discussed by Vargas-De-León
     in\cite{Vargas-2013}, who showed the following behaviors of solutions according to the value of the threshold $\mathcal{R}_0$.
     
     If $\mathcal{R}_0 \leq 1$, then the model (1.1) has only the disease-free equilibrium
     \[
     E_0=\left(\frac{b}{\mu},0,0\right),
     \]
     and moreover, it is globally asymptotically stable, this means that the endemic disease will not appear.
     
     If $\mathcal{R}_0>1$, $E_0$ becomes unstable, and therefore there exists a globally asymptotically stable equilibrium
     \[
     E^*=(S^*,I^*,R^*)=
     \left(
     \frac{b}{\mu\mathcal{R}_0},
     \frac{\mu}{\beta}(\mathcal{R}_0-1),
     \frac{\mu\gamma}{\beta(\mu+\delta)}(\mathcal{R}_0-1)
     \right),
     \]
     which means that the disease will be persistent.
     
      Moreira and Wang\cite{MW-1997} generalized the model to the case with a nonlinear incidence function. Van den Driessche and Zou\cite{DZ-2007} proposed and analyzed a more general SIRI model, which was formulated abstractly as an integro-differential system. In recent years, SIRI epidemic models subject to stochastic perturbations have attracted considerable attention \cite{EHK-2025,ESL-2024,HBS-2024,AEB-2023,LZJH-2023}. Lei and Yang\cite{LY-2017} proposed a stochastic version of the SIRI epidemic model and investigated the dynamical behavior of the stochastic model driven by white noise.  Berrhazi et al.\cite{BECP-2018} extended the work in \cite{LY-2017} by introducing Lévy noise and further investigated the dynamical behavior of the SIRI model under Lévy noise perturbations.
      In \cite{BECP-2018}, the authors extended the model to the following stochastic model driven by Lévy noise:
      \begin{equation}
      	\label{eq:model}
      	\left\{
      	\begin{aligned}
      		dS(t)&=
      		[b-\mu S(t)-\beta S(t)I(t)]dt
      		+\sigma_1S(t)dW_1(t)+
      		\int_Y q_1(y)S(t-)\widetilde{N}(dt,dy),\\
      		dI(t)&=
      		[\beta S(t)I(t)-(\mu+\gamma)I(t)+\delta R(t)]dt
      		+\sigma_2I(t)dW_2(t)
      		+\int_Y q_2(y)I(t-)\widetilde{N}(dt,dy),\\
      		dR(t)&=
      		[\gamma I(t)-(\mu+\delta)R(t)]dt
      		+\sigma_3R(t)dW_3(t)
      		+\int_Y q_3(y)R(t-)\widetilde{N}(dt,dy).
      	\end{aligned}
      	\right.
      \end{equation}
      
      Classical single-group epidemic models typically rely on the homogeneous mixing assumption, under which individuals within the population are considered to have comparable contact patterns and transmission characteristics. However, real populations are often heterogeneous in terms of age, geographical location, behavioral patterns, and mobility, and interactions among different population groups can substantially affect disease transmission. To better characterize cross-infection among heterogeneous population groups, 
      single-group epidemic models have been progressively extended to multi-group 
      or coupled epidemic models. Early studies by Lajmanovich et al.\cite{LY-1976} and Hethcote 
      \cite{Hethcote-1978} investigated epidemic transmission in heterogeneous 
      populations, laying an important foundation for the subsequent development of multi-group epidemic models. Li and Shuai \cite{LS-2010} developed a systematic approach for studying the global stability of coupled differential systems on networks and applied it to multi-group epidemic models with nonlinear incidence rates. Subsequently, multi-group SIS, SIR, SEIR, and SIRS models were further generalized
      to incorporate nonlinear incidence rates, time delays, population migration, and loss of immunity\cite{Sun-2010,SS-2011,SFW-2012,MK-2014,MKE-2015}. To account for the effects of environmental fluctuations, stochastic 
      perturbations have also been incorporated into multi-group epidemic models. Yu et al. \cite{YJS-2009} investigated a two-group SIR epidemic model subject to random perturbations. Subsequently, Ji et al. \cite{JJS-2011,JJYS-2012} studied stochastic multi-group SIR epidemic models and analyzed their extinction, persistence, and long-term dynamical behavior. Related stochastic multi-group models have also been developed for SIS, SEIR, and SIRS epidemic systems \cite{ZD-2014,Fu-2015,Sun2026,Chen2026}.
      Motivated by these studies, Zhang and Yang\cite{ZY-2021} extended the classical SIRI model to a multi-group framework with nonlinear incidence rates:
      \begin{equation}
      	\label{eq:model}
      	\left\{
      	\begin{aligned}
      \frac{dS_i}{dt}
      &= b_i - \sum_{j=1}^{n} \beta_{ij} S_i \varphi_j(I_j)
      - \mu_i S_i, \\[12pt]
      \displaystyle
      \frac{dI_i}{dt}
      &= \sum_{j=1}^{n} \beta_{ij} S_i \varphi_j(I_j)
      - (\mu_i+\gamma_i)I_i + \delta_iR_i, \\[12pt]
      \displaystyle
      \frac{dR_i}{dt}
      &= \gamma_i I_i - (\delta_i+\mu_i)R_i,
    \end{aligned}
    \right.
    \end{equation}
    for $1 \leq k \leq n$.
    They further introduced stochastic white-noise perturbations into the model and investigated the stochastic oscillations of solutions around the disease-free and endemic equilibria, as well as the existence of a stationary distribution and ergodicity.
      
	To the best of our knowledge, the combined effects of inter-group
	transmission, relapse, white noise, and L\'evy jumps in a multi-group
	SIRI epidemic framework have received limited attention. Motivated by the above studies, 
	we extend the multi-group SIRI epidemic model by incorporating both white-noise
	perturbations and L\'evy jumps. Furthermore, we investigate the stability of the disease-free equilibrium of the proposed model and derive sufficient conditions for its stochastic stability and p-th moment exponential stability.
	
	The remainder of this paper is organized as follows. In Section 2, we introduce the stochastic coupled SIRI epidemic model and present some necessary preliminaries and lemmas. In Section 3, we investigate the stochastic stability and p-th moment exponential stability of the disease-free equilibrium. In Section 4, numerical simulations are presented to illustrate the theoretical results. Finally, Section 5 concludes the paper.

	
	\section{Preliminaries and Model Description}
	
	In this section, we first present a stochastic coupled SIRI epidemic model
	driven by white noise and L\'evy noise. We then introduce some necessary preliminaries and several theorems required for the subsequent proofs and stability analysis.
	
	Motivated by models (1.2) and (1.3), we consider the following stochastic multi-group SIRI epidemic model driven by L\'evy noise and incorporating nonlinear incidence functions:
	
	\begin{equation}
		\left\{
		\begin{aligned}
			dS_i(t)
			={}&
			\left[
			b_i-\mu_iS_i(t)
			-\sum_{j=1}^{n}\beta_{ij}S_i(t)\phi_j(I_j(t))
			\right]dt \\
			&+\sigma_{1i}U_{1i}\bigl(S_i(t)-S_i^*\bigr)dW_{1i}(t) \\
			&+\int_Y h_{1i}(y)
			U_{1i}\bigl(S_i(t-)-S_i^*\bigr)
			\widetilde N_i(dt,dy),
			\\[1ex]
			dI_i(t)
			={}&
			\left[
			\sum_{j=1}^{n}\beta_{ij}S_i(t)\phi_j(I_j(t))
			-(\mu_i+\gamma_i)I_i(t)
			+\delta_iR_i(t)
			\right]dt \\
			&+\sigma_{2i}U_{2i}\bigl(I_i(t)-I_i^*\bigr)dW_{2i}(t) \\
			&+\int_Y h_{2i}(y)
			U_{2i}\bigl(I_i(t-)-I_i^*\bigr)
			\widetilde N_i(dt,dy),
			\\[1ex]
			dR_i(t)
			={}&
			\left[
			\gamma_iI_i(t)-(\mu_i+\delta_i)R_i(t)
			\right]dt \\
			&+\sigma_{3i}U_{3i}\bigl(R_i(t)-R_i^*\bigr)dW_{3i}(t) \\
			&+\int_Y h_{3i}(y)
			U_{3i}\bigl(R_i(t-)-R_i^*\bigr)
			\widetilde N_i(dt,dy).
		\end{aligned}
		\right.
		\qquad 1\leq i\leq n.
	\end{equation}
	Suppose that the population is divided into $n$ groups. For
	$i=1,\ldots,n$, $S_i(t)$, $I_i(t)$, and $R_i(t)$ denote the numbers of
	susceptible, infected, and recovered individuals in the $i$th group at time
	$t$, respectively. The parameter $b_i$ represents the recruitment rate of
	the $i$th group, and $\beta_{ij}$ denotes the disease transmission
	coefficient from infected individuals in the $j$th group to susceptible
	individuals in the $i$th group. The parameters
	$\mu_i$, $\gamma_i$, and $\delta_i$ represent the natural death rate,
	recovery rate, and relapse rate of the $i$th group, respectively.
	The function $\phi_j(x)$ denotes the nonlinear incidence function,
	where $x\in[0,+\infty)$ and $j=1,2,\ldots,n$, and satisfies the following
	properties:
	\renewcommand{\labelenumi}{\arabic{enumi})}
	\begin{enumerate}
		\item
		$\phi_j(x)$ is a $C^1$ function on $(0,+\infty)$, and for any $x>0$,
		$
		\phi_j(x)>0, \phi_j(0)=0;
		$
		
		\item
		For $x\in(0,+\infty)$, there exists a positive constant $L_j$ such that
		$
		\phi_j(x)\leq L_jx;
		$
		
		\item
		$
		\lim_{x\to0^+}
		\left(\frac{\phi_j(x)}{x}\right)=L_j;
		$
		
		\item
		For any $x>0$ and $y>0$,
		$
		[\phi_j(x)-\phi_j(y)]
		\left[
		\frac{\phi_j(x)}{x}
		-\frac{\phi_j(y)}{y}
		\right]\leq0.
		$
	\end{enumerate}
	Here, $W_{ki}(t)$, $k=1,2,3$, are standard Brownian motions defined on a complete probability space
	$(\Omega,\mathcal{F},P)$
	equipped with a filtration
	$(\mathcal{F}_t)_{t\geq0}$
	satisfying the usual conditions.
	$N_i(dt,dy)$ is a Poisson random measure on
	$[0,+\infty)\times Y$, and
	$
	\widetilde{N}_i(dt,dy)
	=
	N_i(dt,dy)-\nu_i(dy)dt
	$
	is the corresponding compensated Poisson random measure, which is independent of the Brownian motions $W_{ki}(t)$.
	The measure $\nu_i$ is the intensity measure, and $Y$ is a measurable subset satisfying
	$\nu_i(Y)<\infty$. $\sigma_{1i}$, $\sigma_{2i}$, and $\sigma_{3i}$ denote the intensities of the white-noise perturbations acting on the susceptible, infected, and recovered compartments of the $i$th group, respectively. $h_{1i}(y)$, $h_{2i}(y)$, and $h_{3i}(y)$ describe the corresponding jump amplitudes induced by the L\'evy noise. Let
	$
	E^*=(S_1^*,I_1^*,R_1^*,\ldots,S_n^*,I_n^*,R_n^*)
	$
	be an equilibrium point of model (1.3).
	Here we suppose that the stochastic perturbations preserve the equilibrium
	point $E^*$, that is $
	U_{ki}(0)=0$ for $k=1,2,3, i=1,2,\ldots,n$, and that system (2.1) has a unique global positive solution under some conditions. In general, we could find some conditions to guarantee the unique global positive solution.
	\begin{proposition}
		Suppose that
		\[
		U_{1i}(S_i-S_i^*)
		=
		\frac{S_i}{S_i+S_i^*}(S_i-S_i^*),\quad
		U_{2i}(I_i-I_i^*)
		=
		\frac{I_i}{I_i+I_i^*}(I_i-I_i^*),
		U_{3i}(R_i-R_i^*)
		=
		\frac{R_i}{R_i+R_i^*}(R_i-R_i^*),
		\]
		for $1\leq i\leq n$.
		Assume that $-1<h_{ki}(y)<1$ for
		$k=1,2,3$ and $i=1,2,\ldots,n$.
		Then, for any initial value $X(0)\in\mathbb{R}_{+}^{3n}$,
		system (2.1) has a unique global positive solution $X(t)$ on $t\geq0$,
		and the solution remains in $\mathbb{R}_{+}^{3n}$ with probability 1.
	\end{proposition}
	This proposition can be proved in a similar procedure as
	\cite{ZY-2021} and \cite{BECP-2018}. Therefore, we omit its proof.      
	                      
	Let
	\[
	X_i=(S_i,I_i,R_i)^T,\qquad
	W_i(t)=\bigl(W_{1i}(t),W_{2i}(t),W_{3i}(t)\bigr)^T,
	\]
	and define
	\[
	P_i(X_i)=
	\begin{pmatrix}
		b_i-\mu_iS_i-\displaystyle\sum_{j=1}^{n}
		\beta_{ij}S_i\phi_j(I_j)
		\\[2mm]
		\displaystyle\sum_{j=1}^{n}
		\beta_{ij}S_i\phi_j(I_j)
		-(\mu_i+\gamma_i)I_i+\delta_iR_i
		\\[2mm]
		\gamma_iI_i-(\mu_i+\delta_i)R_i
	\end{pmatrix},
	\]
	\[
	G_i(X_i)=
	\begin{pmatrix}
		\sigma_{1i}U_{1i}(S_i-S_i^*) & 0 & 0
		\\
		0 & \sigma_{2i}U_{2i}(I_i-I_i^*) & 0
		\\
		0 & 0 & \sigma_{3i}U_{3i}(R_i-R_i^*)
	\end{pmatrix},
	\]
	and
	\[
	\Gamma_i(X_i,y)=
	\begin{pmatrix}
		h_{1i}(y)U_{1i}(S_i-S_i^*)
		\\
		h_{2i}(y)U_{2i}(I_i-I_i^*)
		\\
		h_{3i}(y)U_{3i}(R_i-R_i^*)
	\end{pmatrix}.
	\]
	Then system (2.1) can be rewritten as
		\begin{equation}
		\label{eq:general_system}
		dX_i(t)
		=
		P_i(X_i(t))\,dt
		+
		G_i(X_i(t))\,dW_i(t)
		+
		\int_Y
		\Gamma_i(X_i(t-),y)\,
		\widetilde N_i(dt,dy),
		\qquad i=1,2,\ldots,n.
	\end{equation}
	In the following, we introduce some necessary preliminaries and several
	theorems that will be used in the subsequent proofs.
	Consider the stochastic system (2.2),
	where $
	X_i(t)=\bigl(x_{i1}(t),x_{i2}(t),x_{i3}(t)\bigr)^T$, 
	$W_i(t)$ is a three-dimensional standard Brownian motion,
	$G_i(X_i)\in\mathbb{R}^{3\times 3}$, and
	$\widetilde N_i(dt,dy)$ denotes the compensated Poisson random measure
	with L\'evy measure $\nu_i(dy)$.
	For any function \(V_i(X_i,t)\in C^{2,1}(\mathbb{R}^3\times\mathbb{R}_+;\mathbb{R}_+)\), the generalized Itô formula\cite{Oksendal-2005} gives the infinitesimal generator \(\mathcal{L}\) associated with the system as follows:
	\begin{align}
		\mathcal{L}V_i(X_i,t)
		={}&
		\frac{\partial V_i(X_i,t)}{\partial t}
		+
		\left(
		\frac{\partial V_i(X_i,t)}{\partial x_{i1}},
		\frac{\partial V_i(X_i,t)}{\partial x_{i2}},
		\frac{\partial V_i(X_i,t)}{\partial x_{i3}}
		\right)
		P_i(X_i)
		\nonumber\\
		&+
		\frac{1}{2}
		\operatorname{Tr}
		\left[
		G_i^{T}(X_i)
		\left(
		\frac{\partial^2 V_i(X_i,t)}
		{\partial x_{ir}\partial x_{is}}
		\right)_{3\times3}
		G_i(X_i)
		\right]
		\nonumber\\
		&+
		\int_Y
		\Bigg[
		V_i\bigl(X_i+\Gamma_i(X_i,y),t\bigr)
		-
		V_i(X_i,t)
		\nonumber\\
		&
		-
		\left(
		\frac{\partial V_i(X_i,t)}{\partial x_{i1}},
		\frac{\partial V_i(X_i,t)}{\partial x_{i2}},
		\frac{\partial V_i(X_i,t)}{\partial x_{i3}}
		\right)
		\Gamma_i(X_i,y)
		\Bigg]
		\nu_i(dy).
		\label{eq:generator}
	\end{align}
	where
	$
	P_i(X_i)
	=
	\bigl(
	P_{i1}(X_i),
	P_{i2}(X_i),
	P_{i3}(X_i)
	\bigr)^T
	$
	and
	$
	\Gamma_i(X_i,y)
	=
	\bigl(
	\Gamma_{i1}(X_i,y),
	\Gamma_{i2}(X_i,y),
	\Gamma_{i3}(X_i,y)
	\bigr)^T
	$.
\begin{remark}
	For notational convenience, we use $x_{i1}$, $x_{i2}$, and $x_{i3}$ to denote $S_i$, $I_i$, and $R_i$, respectively. Correspondingly, $P_{ik}$ and $\Gamma_{ik}$, $k=1,2,3$, represent the drift and jump coefficients of the corresponding compartments, respectively. 
\end{remark}
	
	In the following, we introduce several conditions and lemmas that will
	be used in the subsequent stability analysis. The following stability
	criteria are adapted from Zhang et al.~\cite{ZLW-2015}. We first state
	several conditions required for these criteria.
	
	\noindent\textbf{A1.}
	For each $i\in\{1,2,\ldots,n\}$, there exist positive constants
	$\alpha_i$, $\beta_i$, and $\varsigma_i$, functions $V_i(X_i,t)$ and
	$F_{ij}(X_i,X_j,t)$, and a matrix $A=(a_{ij})_{n\times n}$ such that
	\begin{equation}
		\label{eq:A1-1}
		\alpha_i |X_i|^p
		\leq
		V_i(X_i,t)
		\leq
		\beta_i |X_i|^p,
	\end{equation}
	and
	\begin{equation}
		\label{eq:A1-2}
		\mathcal{L}V_i(X_i,t)
		\leq
		-\varsigma_i |X_i|^p
		+
		\sum_{j=1}^{n}
		a_{ij}F_{ij}(X_i,X_j,t),
		\qquad t\geq t_0.
	\end{equation}
	
	\medskip
	
	\noindent\textbf{A2.}
	Along each directed cycle $\mathcal{C}$ of the weighted digraph
	$(\mathcal{G},A)$, it holds that
	\begin{equation}
		\label{eq:A2}
		\sum_{(j,i)\in E(\mathcal{C})}
		F_{ij}(X_i,X_j,t)
		\leq 0,
		\qquad t\geq t_0.
	\end{equation}
	Here, $E(\mathcal{C})$ denotes the set of directed edges of the cycle $\mathcal{C}$ in the weighted digraph $(\mathcal{G},A)$.
	
	\medskip
	
	\noindent\textbf{A3.}
	For each $i\in\{1,2,\ldots,n\}$, there exists a continuous
	nondecreasing function
	$\kappa_i:[0,+\infty)\rightarrow[0,+\infty)$ such that $
		\kappa_i(0)=0,
		\kappa_i(x)>0, x>0.$
		
	Suppose that there exist functions $V_i(X_i,t)$,
	$F_{ij}(X_i,X_j,t)$, and a matrix $A=(a_{ij})_{n\times n}$
	such that $(\mathcal{G},A)$ is strongly connected and
	\begin{equation}
		\label{eq:A3-2}
		V_i(0,t)=0,
		\qquad
		V_i(X_i,t)\geq \kappa_i(|X_i|),
	\end{equation}
	and
	\begin{equation}
		\label{eq:A3-3}
		\mathcal{L}V_i(X_i,t)
		\leq
		\sum_{j=1}^{n}
		a_{ij}F_{ij}(X_i,X_j,t).
	\end{equation}
	
	\medskip
	
	\noindent\textbf{A4.}
	For each $i\in\{1,2,\ldots,n\}$, there exist continuous
	nondecreasing functions
	$\kappa_i,\mu_i:[0,+\infty)\rightarrow[0,+\infty)$ such that $
		\kappa_i(0)=\mu_i(0)=0$,
	and$
		\kappa_i(x)>0,
		\mu_i(x)>0,
		\quad x>0$.
	In addition, there exist functions $V_i(X_i,t)$,
	$F_{ij}(X_i,X_j,t)$, a matrix $A=(a_{ij})_{n\times n}$,
	and a positive constant $b_i$ such that
	$(\mathcal{G},A)$ is strongly connected and
	\begin{equation}
		\label{eq:A4-3}
		\kappa_i(|X_i|)
		\leq
		V_i(X_i,t)
		\leq
		\mu_i(|X_i|),
	\end{equation}
	and
	\begin{equation}
		\label{eq:A4-4}
		\mathcal{L}V_i(X_i,t)
		\leq
		-b_iV_i(X_i,t)
		+
		\sum_{j=1}^{n}
		a_{ij}F_{ij}(X_i,X_j,t).
	\end{equation}
	
	The following lemmas are adapted from Theorem 1 and Remark 1 in \cite{ZLW-2015}.
	\begin{lemma}
		Let $(\mathcal{G},A)$ be strongly connected. If conditions A1 and A2
		hold, then there exist constants $C>0$ and
		$\delta\in(0,\varsigma_i/\beta_i]$ such that
		\[
			\mathbb{E}|X(t;t_0,X_0)|^p
			\leq
			Ce^{-\delta t}
		\]
		for some $p>0$ and all $t\geq t_0$. That is, the trivial solution of
		model (2.2) is $p$th-moment exponentially stable.
	\end{lemma}
	
	\begin{lemma}
		For model (2.2), the following statements hold:
		\begin{enumerate}
			\item If conditions A2 and A3 hold, then the trivial solution
			is stochastically stable.
			
			\item If conditions A2 and A4 hold, then the trivial solution
			is stochastically asymptotically stable.
		\end{enumerate}
	\end{lemma}
	
	Throughout this paper, we denote $\nu_i(Y)$ by $\bar{\nu}_i$, and, for simplicity, write
	$S_i(t),I_i(t),R_i(t),h_{ki}(y)$, $k=1,2,3$, as
	$S_i,I_i,R_i,h_{ki}$, respectively.

	\section{Main Results}
	
	In this section, we investigate the stability of the disease-free
	equilibrium of model (2.1) and derive sufficient conditions for stochastic stability and 
	$p$th-moment exponential stability. The disease-free equilibrium of model (2.1) is given by
	$
	E^0
	=
	\left(
	S_1^0,0,0,
	S_2^0,0,0,
	\ldots,
	S_n^0,0,0
	\right),
	$
	where
	$
	S_i^0=\frac{b_i}{\mu_i}, i=1,2,\ldots,n.
	$
	Thus, at the disease-free equilibrium,
	$
	S_i^*=S_i^0,
	I_i^*=0,
	R_i^*=0,
	 i=1,2,\ldots,n.$
	
	To establish sufficient conditions for the stochastic stability of
	the disease-free equilibrium $E_0$, we impose the following assumptions.
	
	\noindent\textbf{B1.}
	For each $i=1,2,\ldots,n$, the state-dependent perturbation
	functions at the disease-free equilibrium $E_0$ satisfy
	\[
		U_{1i}(S_i-S_i^0)
		=
		\frac{S_i}{S_i+S_i^0}(S_i-S_i^0),
		\qquad
		U_{2i}(I_i)=I_i,
		\qquad
		U_{3i}(R_i)=R_i.
	\]
	
	\noindent\textbf{B2.}
	For each $i=1,2,\ldots,n$, there exists  positive constants $m_i$
	such that, for $k=1,2,3$ and all $y\in Y$, $
		|h_{ki}(y)|\leq m_i<1.$
	
	\noindent\textbf{B3.}
	For each $i=1,2,\ldots,n$, 
	\[
		\mu_i>0,
		\frac{1}{8}
		\left(
		\sigma_{1i}^{2}
		+
		\frac{m_i^{2}\bar{\nu}_i}{(1-m_i)^{2}}
		\right)
		-\mu_i
		\leq 0, 
		\sum_{j=1}^{n}
		\beta_{ij}S_i^0L_j-\mu_i
		\leq0.
	\]
	
	Under the above assumptions, we obtain the following result on the
	stochastic stability of the disease-free equilibrium.
	\begin{theorem}
		Assume that the weighted digraph $(\mathcal{G},A)$ is strongly connected
		and that conditions B1--B3 hold, where
		$
		A=(a_{ij})_{n\times n},
		a_{ij}=\beta_{ij}L_jS_i^0.
		$
		Then the disease-free equilibrium $E_0$ of model (2.1) is
		stochastically stable.
	\end{theorem}
	\begin{proof}
		For each $i=1,2,\ldots,n$, let
		$
		X_i=(S_i,I_i,R_i)^T,
		E_i^0=(S_i^0,0,0)^T.
		$
		Consider the Lyapunov function
		\begin{equation}
			\label{eq:Vi_DFE}
			V_i(X_i)
			=
			S_i-S_i^0
			-
			S_i^0\ln\frac{S_i}{S_i^0}
			+
			I_i+R_i.
		\end{equation}
		Then, using $b_i=\mu_iS_i^0$  and applying operator (2.3) to $V_i$, we obtain
		$\mathcal{L}V_i(X_i)$ as follows:
		\begin{align*}
			\mathcal{L}V_i(X_i)
			={}&
			\Bigg[
			\left(
			-\mu_i(S_i-S_i^0)
			-
			\sum_{j=1}^{n}
			\beta_{ij}S_i\phi_j(I_j)
			\right)
			\frac{S_i-S_i^0}{S_i}
			+
			\sum_{j=1}^{n}
			\beta_{ij}S_i\phi_j(I_j)
			-
			(\mu_i+\gamma_i)I_i
			\nonumber\\
			&
			+
			\delta_iR_i
			+
			\gamma_iI_i
			-
			(\mu_i+\delta_i)R_i
			\Bigg]
			+
			\frac{1}{2}
			\sigma_{1i}^{2}
			\left[
			\frac{S_i}{S_i+S_i^0}
			(S_i-S_i^0)
			\right]^2
			\frac{S_i^0}{S_i^2}
			\nonumber\\
			&+
			\int_Y
			\Bigg[
			(S_i-S_i^0)
			+
			h_{1i}
			\frac{S_i}{S_i+S_i^0}
			(S_i-S_i^0)
			-
			S_i^0
			\ln
			\Bigg[
			1+
			\frac{
				(S_i-S_i^0)
				+
				h_{1i}
				\frac{S_i}{S_i+S_i^0}
				(S_i-S_i^0)
			}
			{S_i^0}
			\Bigg]
			\nonumber\\
			&
			-
			\left[
			(S_i-S_i^0)
			-
			S_i^0
			\ln
			\left(
			1+\frac{S_i-S_i^0}{S_i^0}
			\right)
			\right]
			-
			\frac{S_i-S_i^0}{S_i}
			h_{1i}
			\frac{S_i}{S_i+S_i^0}
			(S_i-S_i^0)
			\Bigg]
			\nu_i(dy)
			\nonumber\\
			={}&
			-\mu_i\frac{(S_i-S_i^0)^2}{S_i}
			+
			S_i^0\sum_{j=1}^{n}\beta_{ij}\phi_j(I_j)
			-\mu_iI_i
			-\mu_iR_i
			+
			\frac{\sigma_{1i}^{2}S_i^0(S_i-S_i^0)^2}
			{2(S_i+S_i^0)^2}
			\nonumber\\
			&+
			\int_Y
			S_i^0
			\left[
			r_i-\ln\bigl(1+r_i\bigr)
			\right]
			\nu_i(dy),
			\label{eq:LVi}
		\end{align*}
		where $
			r_i
			=
			h_{1i}
			\frac{S_i-S_i^0}{S_i+S_i^0}$. 
		Let
		$
		f(r)=r-\ln(1+r), r>-1
		$.
		By Taylor's formula, there exists
		$\theta_i\in(0,1)$ such that
		\[
		r_i-\ln\bigl(1+r_i\bigr)
		=
		\frac{r_i^2}
		{2\bigl(1+\theta_ir_i\bigr)^2}.
		\]
		
		Since
		$
		r_i
		=
		h_{1i}
		\frac{S_i-S_i^0}{S_i+S_i^0}
		$, 
		$
		\left|
		\frac{S_i-S_i^0}{S_i+S_i^0}
		\right|<1$, and $
		|h_{1i}|\leq m_i<1,
		$
		we have
		$
		|r_i|\leq m_i<1.
		$
		Hence,
		\[
		1+\theta_ir_i
		\geq
		1-|r_i|
		\geq
		1-m_i>0,
		\]
		and consequently,
		\[
		r_i-\ln\bigl(1+r_i\bigr)
		\leq
		\frac{r_i^2}
		{2(1-m_i)^2}.
		\]
		Therefore,
		\begin{align*}
			\mathcal{L}V_i(X_i)
			\leq{}&
			-\mu_i\frac{(S_i-S_i^0)^2}{S_i}
			+
			S_i^0\sum_{j=1}^{n}\beta_{ij}\phi_j(I_j)
			-\mu_iI_i
			-\mu_iR_i+
			\frac{\sigma_{1i}^{2}S_i^0(S_i-S_i^0)^2}
			{2(S_i+S_i^0)^2}
			\\
			&+
			\frac{m_i^{2}\bar{\nu}_i}
			{2(1-m_i)^2}
			\frac{S_i^0(S_i-S_i^0)^2}
			{(S_i+S_i^0)^2}
			\\
			\leq{}&
			-\mu_i\frac{(S_i-S_i^0)^2}{S_i}
			+
			S_i^0\sum_{j=1}^{n}\beta_{ij}\phi_j(I_j)
			-\mu_iI_i
			-\mu_iR_i
			+
			\frac{1}{8}
			\left(
			\sigma_{1i}^{2}
			+
			\frac{m_i^{2}\bar{\nu}_i}{(1-m_i)^2}
			\right)
			\frac{(S_i-S_i^0)^2}{S_i}.
		\end{align*}
		Using $\phi_j(I_j)\leq L_jI_j$, we further obtain
		\begin{align*}
			\mathcal{L}V_i(X_i)
			\leq{}&
			\left[
			\frac{1}{8}
			\left(
			\sigma_{1i}^{2}
			+
			\frac{m_i^{2}\bar{\nu}_i}{(1-m_i)^2}
			\right)
			-\mu_i
			\right]
			\frac{(S_i-S_i^0)^2}{S_i}
			-\mu_iR_i-\mu_iI_i
			\\
			&+
			\sum_{j=1}^{n}\beta_{ij}S_i^0L_jI_j
			-
			\sum_{j=1}^{n}\beta_{ij}S_i^0L_jI_i
			+
			\sum_{j=1}^{n}\beta_{ij}S_i^0L_jI_i
			\\
			={}&
			\left[
			\frac{1}{8}
			\left(
			\sigma_{1i}^{2}
			+
			\frac{m_i^{2}\bar{\nu}_i}{(1-m_i)^2}
			\right)
			-\mu_i
			\right]
			\frac{(S_i-S_i^0)^2}{S_i}
			\\
			&+
			\left(
			\sum_{j=1}^{n}\beta_{ij}S_i^0L_j-\mu_i
			\right)I_i
			-\mu_iR_i+
			\sum_{j=1}^{n}
			\beta_{ij}S_i^0L_j(I_j-I_i).
		\end{align*}
		By condition B3, it follows that
		\[
		\mathcal{L}V_i(X_i)
		\leq
		\sum_{j=1}^{n}
		\beta_{ij}S_i^0L_j
		(I_j-I_i)
		=
		\sum_{j=1}^{n}
		a_{ij}F_{ij}(X_i,X_j),
		\]
		where
		\[
		a_{ij}
		=
		\beta_{ij}L_jS_i^0,
		\qquad
		F_{ij}(X_i,X_j)
		=
		I_j-I_i.
		\]
		Hence, condition A3 is satisfied.
		Moreover, for any directed cycle $C$ of the weighted digraph
		$(\mathcal{G},A)$,
		\[
		\sum_{(j,i)\in E(C)}
		F_{ij}(X_i,X_j)
		=
		\sum_{(j,i)\in E(C)}
		(I_j-I_i)
		=
		0.
		\]
		Therefore, condition A2 is also satisfied. Consequently, by Lemma~2.3, the disease-free equilibrium $E_0$
		of model (2.1) is stochastically stable.
	\end{proof}
	
	Next, we establish the p-th moment exponential stability of the disease-free equilibrium \(E_0\) under the following conditions.
	
	\noindent\textbf{C1.}
	Let $p\geq2$. For each $i=1,2,\ldots,n$, assume that there exists
	positive constants $\bar S_i$ such that
	$
		S_i(t)\leq \bar S_i,
		 t\geq0, \mathrm{a.s.}
	$
	
	\noindent\textbf{C2.}
	For each $i=1,2,\ldots,n$, there exists a constant
	$m_i\in(0,1)$ such that
	$
		|h_{ki}(y)|\leq m_i,
		k=1,2,3, y\in Y$. 
	Define
	$
		M_i=(1+m_i)^{p-2}m_i^2$.
	
	\noindent\textbf{C3.}
	For each $i=1,2,\ldots,n$,
	\begin{equation}
		\begin{aligned}
			&p\mu_i
			-(p-1)(\delta_i+\gamma_i)
			-(p+1)
			\sum_{j=1}^{n}
			L_j\bar S_i\beta_{ij}
			-\frac{p(p-1)}{2}
			\left(
			M_i\bar{\nu}_i
			+\sigma_{1i}^{2}
			+\sigma_{2i}^{2}
			+\sigma_{3i}^{2}
			\right)
			>0.
		\end{aligned}
	\end{equation}
	\noindent\textbf{C4.}
	For each $i=1,2,\ldots,n$, the state-dependent perturbation
	functions at the disease-free equilibrium $E_0$ satisfy
	\[
	U_{1i}(S_i-S_i^0)
	=
	\frac{S_i}{S_i+S_i^0}(S_i-S_i^0),
	\qquad
	U_{2i}(I_i)=I_i,
	\qquad
	U_{3i}(R_i)=R_i.
	\]
	\begin{theorem}
		Assume that the weighted digraph $(\mathcal{G},A)$ is strongly
		connected and that conditions C1--C4 hold, where
		$
		A=(a_{ij})_{n\times n}$, $
		a_{ij}=\bar S_iL_j\beta_{ij}
		$. 
		Then the disease-free equilibrium $E_0$ of model (2.1) is
		$p$th-moment exponentially stable.
	\end{theorem}
	
	\begin{proof}
		For each $i=1,2,\ldots,n$, let
		$
		X_i=(S_i,I_i,R_i)^T$, $
		E_i^0=(S_i^0,0,0)^T
		$. 
		Consider the Lyapunov function
		\begin{equation}
		V_i(X_i)
		=
		|S_i-S_i^0|^p+I_i^p+R_i^p.
	    \end{equation}
		Then, using $b_i=\mu_iS_i^0$ and applying operator (2.3) to $V_i$,
		we obtain $\mathcal{L}V_i(X_i)$ as follows:
		\begin{align*}
			\mathcal{L}V_i(X_i)
			={}&
			p|S_i-S_i^0|^{p-2}(S_i-S_i^0)
			\left[
			-\mu_i(S_i-S_i^0)
			-\sum_{j=1}^{n}\beta_{ij}S_i\phi_j(I_j)
			\right]
			\\
			&+
			pI_i^{p-1}
			\left[
			\sum_{j=1}^{n}\beta_{ij}S_i\phi_j(I_j)
			-(\mu_i+\gamma_i)I_i
			+\delta_iR_i
			\right]
			+
			pR_i^{p-1}
			\left[
			\gamma_iI_i
			-(\mu_i+\delta_i)R_i
			\right]
			\\
			&+
			\frac{p(p-1)}{2}
			\Bigg[
			\sigma_{1i}^2
			|S_i-S_i^0|^{p-2}
			\left(
			\frac{S_i}{S_i+S_i^0}(S_i-S_i^0)
			\right)^2
			+\sigma_{2i}^2 I_i^p
			+\sigma_{3i}^2 R_i^p
			\Bigg]
			\\
			&+
			\int_Y
			\Bigg[
			\left|
			(S_i-S_i^0)
			+
			h_{1i}
			\frac{S_i}{S_i+S_i^0}
			(S_i-S_i^0)
			\right|^p
			-
			|S_i-S_i^0|^p
			\\
			&
			-
			p|S_i-S_i^0|^{p-2}(S_i-S_i^0)
			h_{1i}
			\frac{S_i}{S_i+S_i^0}
			(S_i-S_i^0)
			\\
			&
			+
			\left(I_i+h_{2i}I_i\right)^p
			-I_i^p
			-pI_i^{p-1}h_{2i}I_i
			+
			\left(R_i+h_{3i}R_i\right)^p
			-R_i^p
			-pR_i^{p-1}h_{3i}R_i
			\Bigg]
			\nu_i(dy).
			\\
			\leq{}&
			p\Bigg[
			-\mu_i|S_i-S_i^0|^p
			-\sum_{j=1}^{n}
			\beta_{ij}|S_i-S_i^0|^p\phi_j(I_j)
			+\sum_{j=1}^{n}
			\beta_{ij}S_i^0|S_i-S_i^0|^{p-1}\phi_j(I_j)
			\\
			&
			+\sum_{j=1}^{n}
			\beta_{ij}I_i^{p-1}S_i\phi_j(I_j)
			-(\mu_i+\gamma_i)I_i^p
			+
			\delta_iR_iI_i^{p-1}
			+\gamma_iR_i^{p-1}I_i
			-(\mu_i+\delta_i)R_i^p
			\Bigg]
			\\
			&+
			\frac{p(p-1)}{2}
			\left(
			\sigma_{1i}^2|S_i-S_i^0|^p
			+\sigma_{2i}^2I_i^p
			+\sigma_{3i}^2R_i^p
			\right)
			\\
			&+
			\int_Y
			\Bigg[
			|S_i-S_i^0|^p
			\Bigg(
			\left(
			1+
			\frac{S_i}{S_i+S_i^0}h_{1i}
			\right)^p
			-1
			-p\frac{S_i}{S_i+S_i^0}h_{1i}
			\Bigg)
			\\
			&
			+I_i^p
			\left[
			(1+h_{2i})^p
			-1-ph_{2i}
			\right]
			+R_i^p
			\left[
			(1+h_{3i})^p
			-1-ph_{3i}
			\right]
			\Bigg]
			\nu_i(dy).
		\end{align*}
		According to the Taylor expansion of
		$
		f(a)=(1+a)^p
		$, 
		at $a=0$, for $a>-1$, there exists $l\in(0,1)$ such that
		\[
		(1+a)^p
		=
		1+pa
		+
		\frac{p(p-1)}{2}
		(1+la)^{p-2}a^2.
		\]
		Let
		$
		q_i=\frac{S_i}{S_i+S_i^0}
		$. 
		Since $S_i>0$ and $S_i^0>0$, it follows that
		$
		0<q_i<1
		$. 
		Therefore, there exists $l_{1i}\in(0,1)$ such that
		\[
		(1+q_i h_{1i})^p
		-1
		-pq_i h_{1i}
		=
		\frac{p(p-1)}{2}
		\left(
		1+l_{1i}q_i h_{1i}
		\right)^{p-2}
		q_i^2h_{1i}^2.
		\]
		Similarly, for $k=2,3$, there exists
		$l_{ki}\in(0,1)$ such that
		\[
		(1+h_{ki})^p
		-1
		-ph_{ki}
		=
		\frac{p(p-1)}{2}
		\left(
		1+l_{ki}h_{ki}
		\right)^{p-2}
		h_{ki}^2.
		\]
		By condition C2,
		$
		|h_{ki}|\leq m_i<1,
	     k=1,2,3
		$. 
		Recall that
		$
		M_i=(1+m_i)^{p-2}m_i^2.
		$
		Since $0<q_i<1$, we have
		\[
		\left(
		1+l_{1i}q_i h_{1i}
		\right)^{p-2}
		q_i^2h_{1i}^2
		\leq M_i,
		\]
		and, for $k=2,3$,
		\[
		\left(
		1+l_{ki}h_{ki}
		\right)^{p-2}
		h_{ki}^2
		\leq M_i.
		\]
		Therefore,
		\begin{align}
			\frac{p(p-1)}{2}
			(1+l_{1i}q_i h_{1i})^{p-2}
			q_i^2h_{1i}^2
			&\leq
			\frac{p(p-1)}{2}M_i,
			\nonumber\\
			\frac{p(p-1)}{2}
			(1+l_{ki}h_{ki})^{p-2}h_{ki}^2
			&\leq
			\frac{p(p-1)}{2}M_i,
			\qquad k=2,3.
			\label{eq:Taylor-bound}
		\end{align}
		According to \eqref{eq:Taylor-bound}, we have
		\begin{align*}
			\mathcal{L}V_i(X_i)
			\leq{}&
			p\Bigg[
			-\mu_i|S_i-S_i^0|^p
			-\sum_{j=1}^{n}
			\beta_{ij}|S_i-S_i^0|^p\phi_j(I_j)
			+\sum_{j=1}^{n}
			\beta_{ij}S_i^0|S_i-S_i^0|^{p-1}\phi_j(I_j)
			\\
			&
			+\sum_{j=1}^{n}
			\beta_{ij}I_i^{p-1}S_i\phi_j(I_j)
			-(\mu_i+\gamma_i)I_i^p
			+\delta_iR_iI_i^{p-1}
			+\gamma_iR_i^{p-1}I_i
			-(\mu_i+\delta_i)R_i^p
			\Bigg]
			\\
			&+
			\frac{p(p-1)}{2}
			\left(
			\sigma_{1i}^2|S_i-S_i^0|^p
			+\sigma_{2i}^2I_i^p
			+\sigma_{3i}^2R_i^p
			\right)
			\frac{p(p-1)}{2}
			M_i\bar{\nu}_i
			\left(
			|S_i-S_i^0|^p+I_i^p+R_i^p
			\right)
			\\
			\leq{}&
			p\Bigg[
			-\mu_i|S_i-S_i^0|^p
			-\sum_{j=1}^{n}
			\beta_{ij}|S_i-S_i^0|^p\phi_j(I_j)
			+\sum_{j=1}^{n}
			\beta_{ij}S_i^0|S_i-S_i^0|^{p-1}\phi_j(I_j)
			\\
			&
			+\sum_{j=1}^{n}
			\beta_{ij}I_i^{p-1}S_i\phi_j(I_j)
			-(\mu_i+\gamma_i)I_i^p
			+\delta_iR_iI_i^{p-1}
			+\gamma_iR_i^{p-1}I_i
			-(\mu_i+\delta_i)R_i^p
			\Bigg]
			\\
			&+
			\frac{p(p-1)}{2}
			\left(
			M_i\bar{\nu}_i
			+\sigma_{1i}^2
			+\sigma_{2i}^2
			+\sigma_{3i}^2
			\right)
			\left(
			|S_i-S_i^0|^p+I_i^p+R_i^p
			\right)
			\\
			\leq{}&
			p\Bigg[
			-\mu_i|S_i-S_i^0|^p
			-(\mu_i+\gamma_i)I_i^p
			-(\mu_i+\delta_i)R_i^p
			+\delta_iR_iI_i^{p-1}
			+\gamma_iR_i^{p-1}I_i
			\\
			&
			+\sum_{j=1}^{n}
			\beta_{ij}S_i^0
			|S_i-S_i^0|^{p-1}\phi_j(I_j)
			+\sum_{j=1}^{n}
			\beta_{ij}S_iI_i^{p-1}\phi_j(I_j)
			\Bigg]
			\\
			&+
			\frac{p(p-1)}{2}
			\left(
			M_i\bar{\nu}_i
			+\sigma_{1i}^2
			+\sigma_{2i}^2
			+\sigma_{3i}^2
			\right)
			\left(
			|S_i-S_i^0|^p+I_i^p+R_i^p
			\right)
			\\
			\leq{}&
			p\Bigg[
			-\mu_i
			\left(
			|S_i-S_i^0|^p+I_i^p+R_i^p
			\right)
			+\delta_iR_iI_i^{p-1}
			+\gamma_iR_i^{p-1}I_i
			\\
			&
			+\sum_{j=1}^{n}
			\beta_{ij}S_i^0L_j
			|S_i-S_i^0|^{p-1}I_j
			+\sum_{j=1}^{n}
			\beta_{ij}L_jS_i
			I_i^{p-1}I_j
			\Bigg]
			\\
			&+
			\frac{p(p-1)}{2}
			\left(
			M_i\bar{\nu}_i
			+\sigma_{1i}^2
			+\sigma_{2i}^2
			+\sigma_{3i}^2
			\right)
			\left(
			|S_i-S_i^0|^p+I_i^p+R_i^p
			\right).
		\end{align*}
		Applying Young's inequality, we obtain
		\begin{align}
			|S_i-S_i^0|^{p-1}I_j
			&\leq
			\frac{p-1}{p}|S_i-S_i^0|^p
			+
			\frac{1}{p}I_j^p,
			\label{eq:young1}\\
			R_iI_i^{p-1}
			&\leq
			\frac{p-1}{p}I_i^p
			+
			\frac{1}{p}R_i^p,
			\label{eq:young2}\\
			R_i^{p-1}I_i
			&\leq
			\frac{p-1}{p}R_i^p
			+
			\frac{1}{p}I_i^p,
			\label{eq:young3}\\
			I_i^{p-1}I_j
			&\leq
			\frac{p-1}{p}I_i^p
			+
			\frac{1}{p}I_j^p,
			\qquad i,j=1,2,\ldots,n.
			\label{eq:young4}
		\end{align}
		By condition C1 and  \eqref{eq:young1}--\eqref{eq:young4}, we obtain
		\begin{align*}
			\mathcal{L}V_i(X_i)
			\leq{}&
			-p\mu_i
			\left(
			|S_i-S_i^0|^p+I_i^p+R_i^p
			\right)
			+
			\delta_i
			\left[
			(p-1)I_i^p+R_i^p
			\right]
			+
			\gamma_i
			\left[
			(p-1)R_i^p+I_i^p
			\right]
			\\
			&+
			\sum_{j=1}^{n}
			\beta_{ij}S_i^0L_j
			\left[
			(p-1)|S_i-S_i^0|^p+I_j^p
			\right]
			+
			\sum_{j=1}^{n}
			\beta_{ij}\bar S_iL_j
			\left[
			(p-1)I_i^p+I_j^p
			\right]
			\\
			&+
			\frac{p(p-1)}{2}
			\left(
			M_i\bar{\nu}_i
			+\sigma_{1i}^2
			+\sigma_{2i}^2
			+\sigma_{3i}^2
			\right)
			\left(
			|S_i-S_i^0|^p+I_i^p+R_i^p
			\right)
			\\
			\leq{}&
			-p\mu_i
			\left(
			|S_i-S_i^0|^p+I_i^p+R_i^p
			\right)
			+
			(p-1)(\delta_i+\gamma_i)
			\left(
			|S_i-S_i^0|^p+I_i^p+R_i^p
			\right)
			\\
			&+
			\sum_{j=1}^{n}
			\beta_{ij}\bar S_iL_j
			(p-1)|S_i-S_i^0|^p
			+
			2\sum_{j=1}^{n}
			\beta_{ij}\bar S_iL_j
			\left(
			I_j^p-I_i^p
			\right)
			+
			(p+1)
			\sum_{j=1}^{n}
			\beta_{ij}\bar S_iL_j I_i^p
			\\
			&+
			\frac{p(p-1)}{2}
			\left(
			M_i\bar{\nu}_i
			+\sigma_{1i}^2
			+\sigma_{2i}^2
			+\sigma_{3i}^2
			\right)
			\left(
			|S_i-S_i^0|^p+I_i^p+R_i^p
			\right)
			\\
			\leq{}&
			-p\mu_i
			\left(
			|S_i-S_i^0|^p+I_i^p+R_i^p
			\right)
			+
			(p-1)(\delta_i+\gamma_i)
			\left(
			|S_i-S_i^0|^p+I_i^p+R_i^p
			\right)
			\\
			&+
			\sum_{j=1}^{n}
			\beta_{ij}\bar S_iL_j
			(p+1)|S_i-S_i^0|^p
			+
			2\sum_{j=1}^{n}
			\beta_{ij}\bar S_iL_j
			\left(
			I_j^p-I_i^p
			\right)
			+
			(p+1)
			\sum_{j=1}^{n}
			\beta_{ij}\bar S_iL_j I_i^p
			\\
			&+
			\frac{p(p-1)}{2}
			\left(
			M_i\bar{\nu}_i
			+\sigma_{1i}^2
			+\sigma_{2i}^2
			+\sigma_{3i}^2
			\right)
			\left(
			|S_i-S_i^0|^p+I_i^p+R_i^p
			\right)
			\\
			\leq{}&
			\Bigg[
			-p\mu_i
			+(p-1)(\delta_i+\gamma_i)
			+(p+1)
			\sum_{j=1}^{n}
			L_j\bar S_i\beta_{ij}
			\\
			&
			+
			\frac{p(p-1)}{2}
			\left(
			M_i\bar{\nu}_i
			+\sigma_{1i}^2
			+\sigma_{2i}^2
			+\sigma_{3i}^2
			\right)
			\Bigg]
			\left(
			|S_i-S_i^0|^p+I_i^p+R_i^p
			\right)
			\\
			&+
			2\sum_{j=1}^{n}
			\beta_{ij}\bar S_iL_j
			\left(
			I_j^p-I_i^p
			\right)
			\\
			\triangleq{}&
			-\xi_i
			\left(
			|S_i-S_i^0|^p+I_i^p+R_i^p
			\right)
			+
			2\sum_{j=1}^{n}
			a_{ij}
			\left(
			I_j^p-I_i^p
			\right),
		\end{align*}
		where
		\[
		\xi_i
		=
		p\mu_i
		-(p-1)(\delta_i+\gamma_i)
		-(p+1)
		\sum_{j=1}^{n}
		L_j\bar S_i\beta_{ij}
		-
		\frac{p(p-1)}{2}
		\left(
		M_i\bar{\nu}_i
		+\sigma_{1i}^2
		+\sigma_{2i}^2
		+\sigma_{3i}^2
		\right)
		\]
		and
		$
		a_{ij}
		=
		\beta_{ij}\bar S_iL_j$. 
		By condition C3, it follows that
		$
		\xi_i>0, i=1,2,\ldots,n$. 
		Hence,
		\[
		\mathcal{L}V_i(X_i)
		\leq
		-\xi_i V_i(X_i)
		+
		\sum_{j=1}^{n}
		a_{ij}F_{ij}(X_i,X_j),
		\]
		where
		$
		F_{ij}(X_i,X_j)
		=
		2\left(I_j^p-I_i^p\right).
		$
		Moreover, for any directed cycle $C$ of the weighted digraph
		$(\mathcal{G},A)$,
		\[
		\sum_{(j,i)\in E(C)}
		F_{ij}(X_i,X_j)
		=
		2\sum_{(j,i)\in E(C)}
		\left(I_j^p-I_i^p\right)
		=
		0.
		\]
		Therefore, condition A1 and A2 are  satisfied. Consequently, by Lemma~1,
		the disease-free equilibrium $E_0$ of model (2.1) is
		$p$th-moment exponentially stable.

		\end{proof}
		\begin{remark}
		Following Remark 5 in \cite{ZLW-2015}, when the conditions of Theorem 3.2 are satisfied for
			$p=2$, by Jensen's inequality, for $0<p<2$, we have
			\[
			\mathbb{E}|X(t)-E_0|^p
			=
			\mathbb{E}
			\left[
			\left(
			|X(t)-E_0|^2
			\right)^{p/2}
			\right]
			\leq
			\left[
			\mathbb{E}|X(t)-E_0|^2
			\right]^{p/2}.
			\]
			If
			\[
			\mathbb{E}|X(t)-E_0|^2
			\leq
			Ce^{-\delta t},
			\]
			for some constants $C>0$ and $\delta>0$, then
			\[
			\mathbb{E}|X(t)-E_0|^p
			\leq
			C^{p/2}
			e^{-\frac{p\delta}{2}t}.
			\]
			Therefore, the disease-free equilibrium $E_0$ of model (2.1) is also
			$p$th-moment exponentially stable for $0<p<2$.
		\end{remark}
		
	   \begin{remark}
	   	It follows from the proof of Theorem 3.2 that conditions A2 and A4
	   	are satisfied. Therefore, by Lemma~2.3, the disease-free equilibrium
	   	$E_0$ of model (2.1) is stochastically asymptotically stable.
	   \end{remark}

	\section{Numerical Simulations}
	
	In this section, numerical simulations are carried out to verify the
	theoretical results obtained in the previous section. In particular,
	we illustrate the stochastic stability and the $p$th-moment exponential
	stability of the disease-free equilibrium under suitable parameter
	settings.
	
	We first consider the stochastic stability of the disease-free
	equilibrium $E_0$. 
	The network topology is generated by the Watts--Strogatz small-world
	network with $K=6$ and rewiring probability $q=0.3$. To further illustrate the theoretical results, three different sets of
	parameter values satisfying the conditions of Theorem 3.1 are selected
	for numerical simulations. In this case, $S_i^0=1$ and
	$b_i=\mu_i$ for $i=1,2,\ldots,15$. To verify the sufficient conditions
	of Theorem 3.1, define
	\[
	\rho_i
	=
	\mu_i-\frac{1}{8}
	\left(
	\sigma_{1i}^2+
	\frac{m_i^2\bar{\nu}_i}{(1-m_i)^2}
	\right),
	\]
	and
	\[
	\zeta_i
	=
	\mu_i-\sum_{j=1}^{15}\beta_{ij}S_i^0L_j.
	\]
	For the first parameter set, the parameter values are listed in Table 1.
	\begin{table}[htbp]
		\centering
		\caption{Parameter values for the first numerical experiment.}
		\label{tab:parameter-set1}
		\resizebox{\textwidth}{!}{
			\begin{tabular}{c c c c c c c c c c c c c c}
				\hline
				$i$
				& $\mu_i$
				& $\gamma_i$
				& $\delta_i$
				& $L_i$
				& $\kappa_i$
				& $\sigma_{1i}$
				& $\sigma_{2i}$
				& $\sigma_{3i}$
				& $\bar{\nu}_i$
				& $\eta_{1i}$
				& $\eta_{2i}$
				& $\eta_{3i}$
				& $m_i$ \\
				\hline
				1  & 0.3235 & 0.0613 & 0.0247 & 1.0407 & 0.5601 & 1.4343 & 0.8781 & 0.7056 & 0.4239 & 0.3980 & 0.2841 & 0.2969 & 0.3980 \\
				2  & 0.3360 & 0.0777 & 0.0220 & 1.0532 & 0.6133 & 1.5057 & 0.8899 & 0.7317 & 0.4988 & 0.2818 & 0.2871 & 0.3443 & 0.3443 \\
				3  & 0.2896 & 0.0528 & 0.0383 & 1.0767 & 0.3945 & 1.3602 & 0.8060 & 0.7792 & 0.4915 & 0.3026 & 0.2889 & 0.3711 & 0.3711 \\
				4  & 0.3410 & 0.0672 & 0.0259 & 1.0393 & 0.6085 & 1.4434 & 0.7735 & 0.8178 & 0.5995 & 0.3948 & 0.3530 & 0.3391 & 0.3948 \\
				5  & 0.3246 & 0.0701 & 0.0279 & 1.0090 & 0.4900 & 1.4474 & 0.8327 & 0.7306 & 0.5210 & 0.3225 & 0.3435 & 0.3469 & 0.3469 \\
				6  & 0.3583 & 0.0645 & 0.0211 & 1.0277 & 0.3286 & 1.5255 & 0.9291 & 0.7075 & 0.5758 & 0.3896 & 0.3874 & 0.3732 & 0.3896 \\
				7  & 0.2991 & 0.0781 & 0.0399 & 0.9674 & 0.3938 & 1.3698 & 0.9086 & 0.7345 & 0.4562 & 0.3224 & 0.2855 & 0.3518 & 0.3518 \\
				8  & 0.3077 & 0.0667 & 0.0295 & 0.9158 & 0.6697 & 1.4058 & 0.9193 & 0.8338 & 0.4212 & 0.3777 & 0.3975 & 0.3737 & 0.3975 \\
				9  & 0.3076 & 0.0695 & 0.0384 & 1.0760 & 0.3849 & 1.3952 & 0.8739 & 0.8176 & 0.5932 & 0.3788 & 0.3768 & 0.3263 & 0.3788 \\
				10 & 0.2878 & 0.0506 & 0.0319 & 1.0983 & 0.3118 & 1.3301 & 0.9106 & 0.7558 & 0.4846 & 0.3850 & 0.3584 & 0.3855 & 0.3855 \\
				11 & 0.3336 & 0.0713 & 0.0211 & 0.9296 & 0.4321 & 1.4502 & 0.7758 & 0.8898 & 0.4377 & 0.3921 & 0.3775 & 0.3139 & 0.3921 \\
				12 & 0.3039 & 0.0675 & 0.0319 & 1.0563 & 0.5581 & 1.4206 & 0.7716 & 0.8952 & 0.4584 & 0.3265 & 0.3024 & 0.3396 & 0.3396 \\
				13 & 0.3571 & 0.0731 & 0.0306 & 0.9873 & 0.6240 & 1.5499 & 0.9411 & 0.7972 & 0.4351 & 0.3659 & 0.3499 & 0.3024 & 0.3659 \\
				14 & 0.2949 & 0.0689 & 0.0330 & 0.9989 & 0.3759 & 1.3301 & 0.8143 & 0.7429 & 0.5400 & 0.3190 & 0.3809 & 0.3611 & 0.3809 \\
				15 & 0.3500 & 0.0654 & 0.0329 & 1.0676 & 0.4220 & 1.5427 & 0.8035 & 0.7195 & 0.4885 & 0.3021 & 0.3075 & 0.3286 & 0.3286 \\
				\hline
			\end{tabular}
		}
	\end{table}
	
	\FloatBarrier
	
\begin{figure}[htbp]
		\centering
		\includegraphics[width=0.79\textwidth]{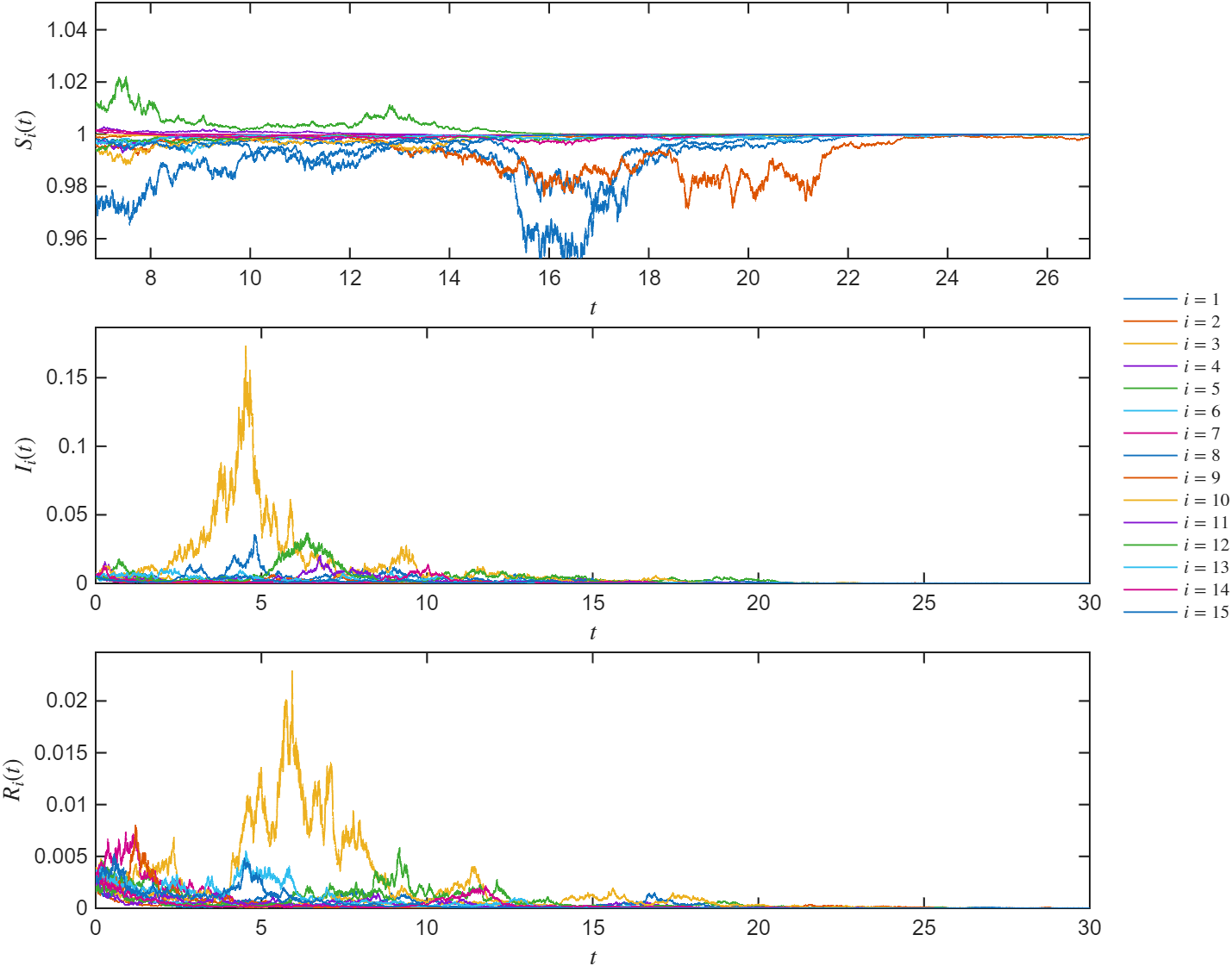}
		\caption{sample paths of $S_i(t)$,
			$I_i(t)$, $R_i(t)$, $i=1,2,\ldots,15$, for the first parameter set.}
		\label{fig:group1}
	\end{figure}

	For the first parameter set, direct calculation gives
	\[
	\max_{1\leq i\leq15}m_i=0.3980<1,
	\qquad
	\min_{1\leq i\leq15}\rho_i=0.0354>0,
	\qquad
	\min_{1\leq i\leq15}\zeta_i=0.0352>0.
	\]
	Moreover, the weighted digraph $(\mathcal{G},A)$ is strongly connected.
	Hence, the conditions of Theorem 3.1 are satisfied. Figure~\ref{fig:group1} shows the sample paths of $S_i(t)$,
	$I_i(t)$, and $R_i(t)$, $i=1,2,\ldots,15$, corresponding to the first parameter set.
	
	\FloatBarrier
	
	For the second parameter set, the corresponding parameter values are
	listed in Table~\ref{tab:parameter-set2}.
	
	\begin{table}[htbp]
		\centering
		\caption{Parameter values for the second numerical experiment.}
		\label{tab:parameter-set2}
		\resizebox{\textwidth}{!}{
			\begin{tabular}{c c c c c c c c c c c c c c}
				\hline
				$i$
				& $\mu_i$
				& $\gamma_i$
				& $\delta_i$
				& $L_i$
				& $\kappa_i$
				& $\sigma_{1i}$
				& $\sigma_{2i}$
				& $\sigma_{3i}$
				& $\bar{\nu}_i$
				& $\eta_{1i}$
				& $\eta_{2i}$
				& $\eta_{3i}$
				& $m_i$ \\
				\hline
				1  & 0.3235 & 0.0526 & 0.0279 & 0.9717 & 0.5651 & 1.4403 & 0.8234 & 0.7695 & 0.5561 & 0.3893 & 0.3241 & 0.3180 & 0.3893 \\
				2  & 0.3338 & 0.0614 & 0.0222 & 0.9634 & 0.3625 & 1.4942 & 0.9215 & 0.8719 & 0.5437 & 0.3252 & 0.3032 & 0.2839 & 0.3252 \\
				3  & 0.2952 & 0.0579 & 0.0238 & 1.0058 & 0.4464 & 1.3718 & 0.8513 & 0.8019 & 0.4593 & 0.3529 & 0.3036 & 0.2905 & 0.3529 \\
				4  & 0.2819 & 0.0648 & 0.0261 & 0.9601 & 0.5608 & 1.3223 & 0.8922 & 0.7085 & 0.5219 & 0.3578 & 0.3866 & 0.3481 & 0.3866 \\
				5  & 0.2990 & 0.0510 & 0.0214 & 1.0167 & 0.6650 & 1.3719 & 0.8709 & 0.7173 & 0.4747 & 0.3034 & 0.3081 & 0.3306 & 0.3306 \\
				6  & 0.3332 & 0.0661 & 0.0309 & 0.9763 & 0.6945 & 1.4503 & 0.7918 & 0.7021 & 0.5228 & 0.2955 & 0.3247 & 0.3783 & 0.3783 \\
				7  & 0.3073 & 0.0569 & 0.0265 & 0.9657 & 0.6186 & 1.4080 & 0.8626 & 0.7984 & 0.5075 & 0.3204 & 0.3411 & 0.2970 & 0.3411 \\
				8  & 0.2820 & 0.0520 & 0.0257 & 0.9720 & 0.3602 & 1.3376 & 0.9459 & 0.7505 & 0.4108 & 0.3348 & 0.3784 & 0.3463 & 0.3784 \\
				9  & 0.2985 & 0.0608 & 0.0356 & 1.0443 & 0.6137 & 1.3659 & 0.7821 & 0.7097 & 0.5631 & 0.3920 & 0.3718 & 0.3602 & 0.3920 \\
				10 & 0.3446 & 0.0548 & 0.0219 & 1.0531 & 0.5706 & 1.4772 & 0.8134 & 0.8128 & 0.5984 & 0.3575 & 0.3157 & 0.3718 & 0.3718 \\
				11 & 0.2906 & 0.0692 & 0.0301 & 1.0507 & 0.4098 & 1.3664 & 0.7625 & 0.7425 & 0.4282 & 0.3907 & 0.3713 & 0.3365 & 0.3907 \\
				12 & 0.3043 & 0.0635 & 0.0349 & 0.9125 & 0.5576 & 1.3612 & 0.9116 & 0.7550 & 0.4855 & 0.3518 & 0.3844 & 0.3926 & 0.3926 \\
				13 & 0.3215 & 0.0784 & 0.0241 & 1.0729 & 0.4594 & 1.3979 & 0.9280 & 0.7548 & 0.5401 & 0.3989 & 0.3854 & 0.2860 & 0.3989 \\
				14 & 0.3070 & 0.0716 & 0.0389 & 1.0248 & 0.4833 & 1.3752 & 0.8966 & 0.7583 & 0.4343 & 0.2948 & 0.3892 & 0.2983 & 0.3892 \\
				15 & 0.3395 & 0.0665 & 0.0259 & 0.9359 & 0.4011 & 1.5025 & 0.9067 & 0.7651 & 0.4561 & 0.2900 & 0.3326 & 0.3410 & 0.3410 \\
				\hline
			\end{tabular}
		}
	\end{table}
	
	\FloatBarrier
	
\begin{figure}[htbp]
		\centering
		\includegraphics[width=0.80\textwidth]{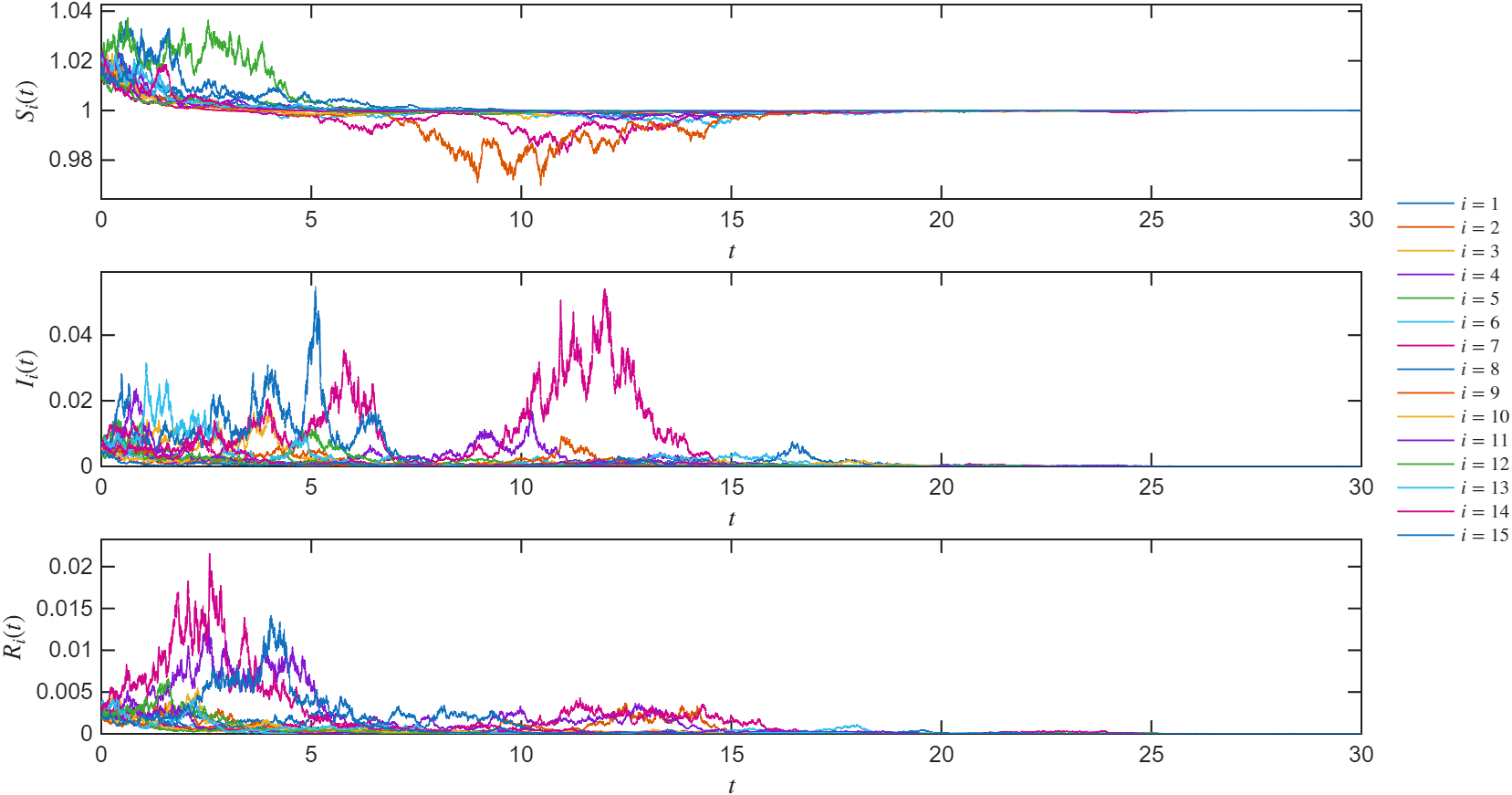}
		\caption{sample paths of $S_i(t)$,
			$I_i(t)$, $R_i(t)$, $i=1,2,\ldots,15$, for the second parameter set.}
		\label{fig:group2}
	\end{figure}

	For the second parameter set, direct calculation gives
	\[
	\max_{1\leq i\leq15}m_i=0.3989<1,
	\qquad
	\min_{1\leq i\leq15}\rho_i=0.0352>0,
	\qquad
	\min_{1\leq i\leq15}\zeta_i=0.0361>0.
	\]
	Moreover, the weighted digraph $(\mathcal{G},A)$ is strongly connected.
	Hence, the conditions of Theorem 3.1 are satisfied.
	The corresponding sample paths of $S_i(t)$, $I_i(t)$, and $R_i(t)$,
	$i=1,2,\ldots,15$, under the second parameter set are shown in
	Figure~\ref{fig:group2}.
	
	\FloatBarrier
	
	Finally, we consider the third parameter set. The corresponding
	parameter values are listed in Table~\ref{tab:parameter-set3}.
	\begin{table}[htbp]
		\centering
		\caption{Parameter values for the third numerical experiment.}
		\label{tab:parameter-set3}
		\resizebox{\textwidth}{!}{
			\begin{tabular}{c c c c c c c c c c c c c c}
				\hline
				$i$
				& $\mu_i$
				& $\gamma_i$
				& $\delta_i$
				& $L_i$
				& $\kappa_i$
				& $\sigma_{1i}$
				& $\sigma_{2i}$
				& $\sigma_{3i}$
				& $\bar{\nu}_i$
				& $\eta_{1i}$
				& $\eta_{2i}$
				& $\eta_{3i}$
				& $m_i$ \\
				\hline
				1  & 0.3254 & 0.0778 & 0.0351 & 0.9647 & 0.3172 & 1.4351 & 0.7982 & 0.8928 & 0.4663 & 0.3014 & 0.3313 & 0.3691 & 0.3691 \\
				2  & 0.3490 & 0.0738 & 0.0376 & 1.0984 & 0.5581 & 1.5420 & 0.7956 & 0.8237 & 0.4049 & 0.3573 & 0.3542 & 0.3240 & 0.3573 \\
				3  & 0.3335 & 0.0591 & 0.0394 & 0.9008 & 0.6639 & 1.4325 & 0.9379 & 0.7876 & 0.5672 & 0.3798 & 0.3904 & 0.3207 & 0.3904 \\
				4  & 0.3167 & 0.0699 & 0.0215 & 1.0825 & 0.5307 & 1.3714 & 0.8651 & 0.8007 & 0.5893 & 0.3388 & 0.3688 & 0.3977 & 0.3977 \\
				5  & 0.3381 & 0.0620 & 0.0334 & 1.0779 & 0.3295 & 1.4968 & 0.7670 & 0.8432 & 0.4613 & 0.3507 & 0.2969 & 0.3181 & 0.3507 \\
				6  & 0.2852 & 0.0609 & 0.0337 & 0.9769 & 0.6925 & 1.3140 & 0.8268 & 0.8840 & 0.5944 & 0.2897 & 0.3861 & 0.3488 & 0.3861 \\
				7  & 0.3196 & 0.0530 & 0.0210 & 1.0341 & 0.4094 & 1.4368 & 0.8847 & 0.8161 & 0.4356 & 0.3799 & 0.3438 & 0.3821 & 0.3821 \\
				8  & 0.3178 & 0.0584 & 0.0287 & 1.0942 & 0.4885 & 1.4095 & 0.9073 & 0.7904 & 0.5965 & 0.3647 & 0.3711 & 0.2975 & 0.3711 \\
				9  & 0.3241 & 0.0668 & 0.0208 & 1.0468 & 0.5393 & 1.4327 & 0.9233 & 0.8509 & 0.5693 & 0.2803 & 0.3688 & 0.3635 & 0.3688 \\
				10 & 0.3133 & 0.0765 & 0.0390 & 1.0809 & 0.3245 & 1.4145 & 0.7931 & 0.8620 & 0.5398 & 0.3012 & 0.3132 & 0.3704 & 0.3704 \\
				11 & 0.2975 & 0.0761 & 0.0255 & 1.0788 & 0.5146 & 1.3934 & 0.8420 & 0.7775 & 0.4856 & 0.3332 & 0.2939 & 0.3297 & 0.3332 \\
				12 & 0.3287 & 0.0744 & 0.0273 & 0.9999 & 0.3105 & 1.4533 & 0.9254 & 0.7310 & 0.5345 & 0.2809 & 0.3272 & 0.3533 & 0.3533 \\
				13 & 0.3311 & 0.0628 & 0.0230 & 1.0002 & 0.3280 & 1.4303 & 0.8772 & 0.7035 & 0.5810 & 0.3130 & 0.3941 & 0.3571 & 0.3941 \\
				14 & 0.3448 & 0.0755 & 0.0355 & 1.0398 & 0.5007 & 1.5219 & 0.8429 & 0.8729 & 0.5631 & 0.3408 & 0.3438 & 0.3120 & 0.3438 \\
				15 & 0.2983 & 0.0697 & 0.0375 & 0.9789 & 0.6487 & 1.3535 & 0.8927 & 0.7650 & 0.4968 & 0.3610 & 0.3901 & 0.3320 & 0.3901 \\
				\hline
			\end{tabular}
		}
	\end{table}
	
	\FloatBarrier
	
\begin{figure}[htbp]
		\centering
		\includegraphics[width=0.80\textwidth]{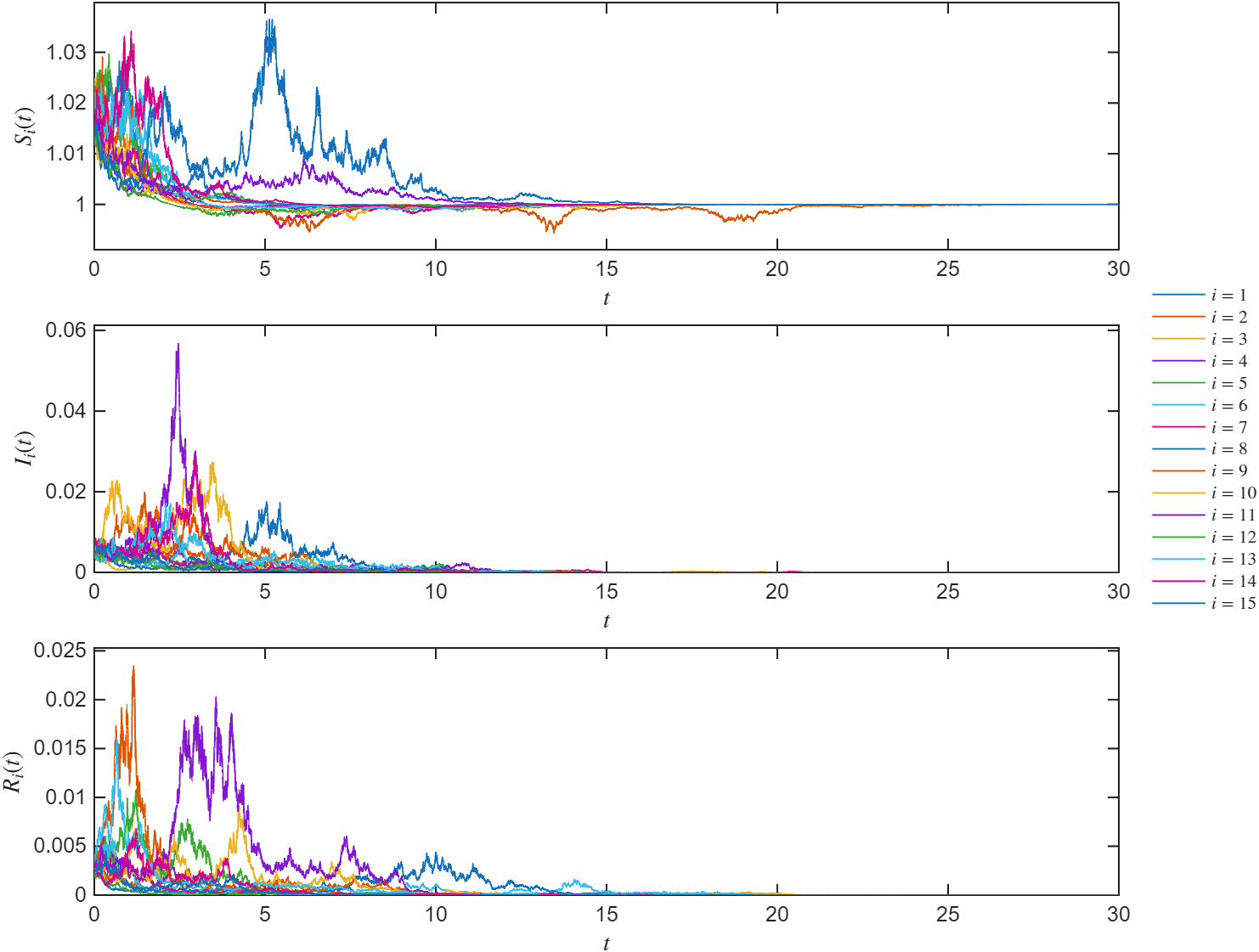}
		\caption{sample paths of $S_i(t)$,
			$I_i(t)$, $R_i(t)$, $i=1,2,\ldots,15$, for the third parameter set.}
		\label{fig:group3}
	\end{figure}

	For the third parameter set, direct calculation gives
	\[
	\max_{1\leq i\leq15}m_i=0.3977<1,
	\qquad
	\min_{1\leq i\leq15}\rho_i=0.0360>0,
	\qquad
	\min_{1\leq i\leq15}\zeta_i=0.0351>0.
	\]
	Moreover, the weighted digraph $(\mathcal{G},A)$ is strongly connected.
	Hence, the conditions of Theorem 3.1 are satisfied.The corresponding sample paths of $S_i(t)$, $I_i(t)$, and $R_i(t)$,
	$i=1,2,\ldots,15$, under the third parameter set are shown in
	Figure~\ref{fig:group3}.
	
	\FloatBarrier
	
	Figures~\ref{fig:group1}--\ref{fig:group3} illustrate the sample
	paths of $S_i(t)$, $I_i(t)$, and $R_i(t)$ for three different parameter
	sets satisfying the conditions of Theorem 3.1. Despite the random
	fluctuations induced by Brownian motion and L\'evy jumps, the sample
	paths remain close to the disease-free equilibrium and exhibit stable
	stochastic behavior. These numerical observations are consistent with
	the stochastic stability result obtained in Theorem 3.1.
	
	Having illustrated the stochastic stability of the disease-free
	equilibrium, we next consider its $p$th-moment exponential stability.
	To verify the result established in Theorem 3.2, a set of parameter
	values satisfying conditions C1--C3 is selected. In particular, the
	cases $p=2$, $p=4$, and $p=6$ are considered in the numerical
	simulations. The network topology and the nonlinear incidence function are kept
	the same as those used in the preceding simulations. For simplicity, we set $
	S_i^0=1, b_i=\mu_i,  i=1,2,\ldots,15
	$. 
	The remaining parameter values used in the $p$th-moment exponential
	stability simulation are listed in Table~\ref{tab:pth-parameters}.
	
	\begin{table}[htbp]
		\centering
		\caption{Parameter values for the $p$th-moment exponential stability simulation.}
		\label{tab:pth-parameters}
		\resizebox{\textwidth}{!}{
			\begin{tabular}{c c c c c c c c c c c c c c c}
				\hline
				$i$
				& $\mu_i$
				& $\gamma_i$
				& $\delta_i$
				& $L_i$
				& $\kappa_i$
				& $\bar S_i$
				& $\sigma_{1i}$
				& $\sigma_{2i}$
				& $\sigma_{3i}$
				& $\bar{\nu}_i$
				& $\eta_{1i}$
				& $\eta_{2i}$
				& $\eta_{3i}$
				& $m_i$ \\
				\hline
				1  & 0.5774 & 0.0536 & 0.0176 & 1.0587 & 0.5217 & 1.2371 & 0.2589 & 0.1746 & 0.1561 & 0.5279 & 0.1627 & 0.1790 & 0.1483 & 0.1790 \\
				2  & 0.5649 & 0.0527 & 0.0208 & 1.0182 & 0.6178 & 1.2557 & 0.2359 & 0.1590 & 0.1422 & 0.6545 & 0.1643 & 0.1476 & 0.1824 & 0.1824 \\
				3  & 0.5950 & 0.0599 & 0.0282 & 0.9737 & 0.6959 & 1.2554 & 0.2263 & 0.1526 & 0.1365 & 0.6646 & 0.1858 & 0.1896 & 0.1520 & 0.1896 \\
				4  & 0.5536 & 0.0456 & 0.0194 & 1.0857 & 0.3810 & 1.2515 & 0.2329 & 0.1570 & 0.1404 & 0.6151 & 0.1956 & 0.1415 & 0.1998 & 0.1998 \\
				5  & 0.5220 & 0.0519 & 0.0168 & 1.0834 & 0.5700 & 1.2205 & 0.1966 & 0.1325 & 0.1185 & 0.4553 & 0.1935 & 0.1506 & 0.1469 & 0.1935 \\
				6  & 0.5054 & 0.0562 & 0.0204 & 0.9365 & 0.4074 & 1.2528 & 0.2233 & 0.1506 & 0.1347 & 0.5874 & 0.1847 & 0.1629 & 0.1478 & 0.1847 \\
				7  & 0.5355 & 0.0644 & 0.0178 & 0.9568 & 0.6726 & 1.2584 & 0.1954 & 0.1317 & 0.1178 & 0.6109 & 0.1960 & 0.1476 & 0.1710 & 0.1960 \\
				8  & 0.5070 & 0.0409 & 0.0214 & 1.0180 & 0.6965 & 1.2544 & 0.2186 & 0.1474 & 0.1318 & 0.4658 & 0.1518 & 0.1951 & 0.1448 & 0.1951 \\
				9  & 0.5593 & 0.0614 & 0.0230 & 1.0860 & 0.5525 & 1.2350 & 0.2530 & 0.1706 & 0.1526 & 0.5029 & 0.1515 & 0.1717 & 0.1417 & 0.1717 \\
				10 & 0.5895 & 0.0430 & 0.0290 & 0.9478 & 0.4539 & 1.2476 & 0.2616 & 0.1763 & 0.1577 & 0.5814 & 0.1610 & 0.1481 & 0.1837 & 0.1837 \\
				11 & 0.5761 & 0.0488 & 0.0184 & 1.0255 & 0.3551 & 1.2494 & 0.2531 & 0.1706 & 0.1526 & 0.5267 & 0.1561 & 0.1759 & 0.1884 & 0.1884 \\
				12 & 0.5006 & 0.0560 & 0.0282 & 0.9844 & 0.5334 & 1.2562 & 0.1861 & 0.1254 & 0.1122 & 0.6405 & 0.1993 & 0.1494 & 0.1604 & 0.1993 \\
				13 & 0.5348 & 0.0575 & 0.0156 & 0.9784 & 0.5567 & 1.2371 & 0.2330 & 0.1571 & 0.1405 & 0.6590 & 0.1480 & 0.1638 & 0.1518 & 0.1638 \\
				14 & 0.5109 & 0.0486 & 0.0214 & 0.9371 & 0.3266 & 1.2231 & 0.2206 & 0.1488 & 0.1331 & 0.6164 & 0.1458 & 0.1587 & 0.1623 & 0.1623 \\
				15 & 0.5350 & 0.0568 & 0.0274 & 0.9963 & 0.6216 & 1.2596 & 0.2268 & 0.1529 & 0.1367 & 0.5712 & 0.1956 & 0.1962 & 0.1939 & 0.1962 \\
				\hline
			\end{tabular}
		}
	\end{table}
	
	\FloatBarrier
	
\begin{figure}[htbp]
		\centering
		
		\begin{subfigure}{0.32\textwidth}
			\centering
			\includegraphics[width=\textwidth]{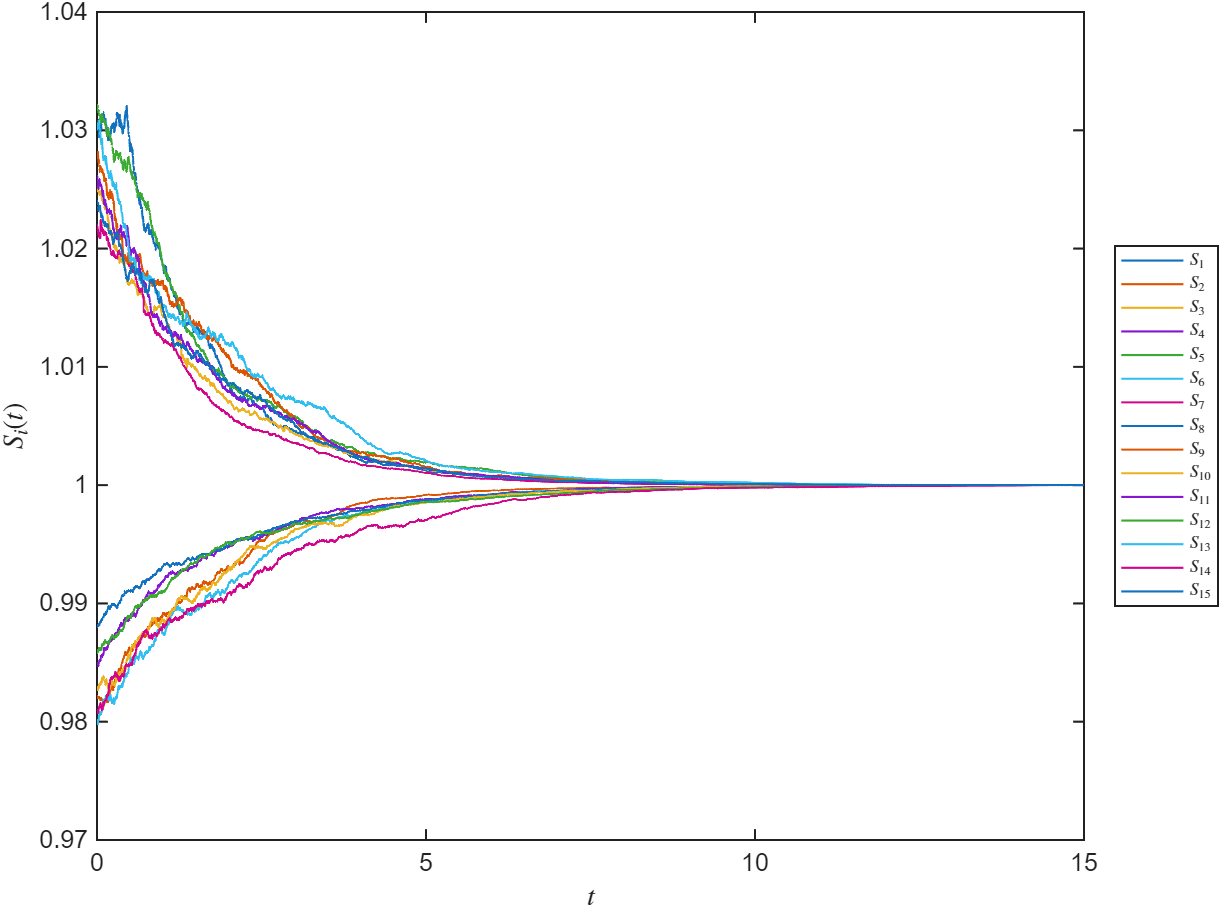}
			\caption{Sample paths of $S_i(t)$}
		\end{subfigure}
		\begin{subfigure}{0.32\textwidth}
			\centering
			\includegraphics[width=\textwidth]{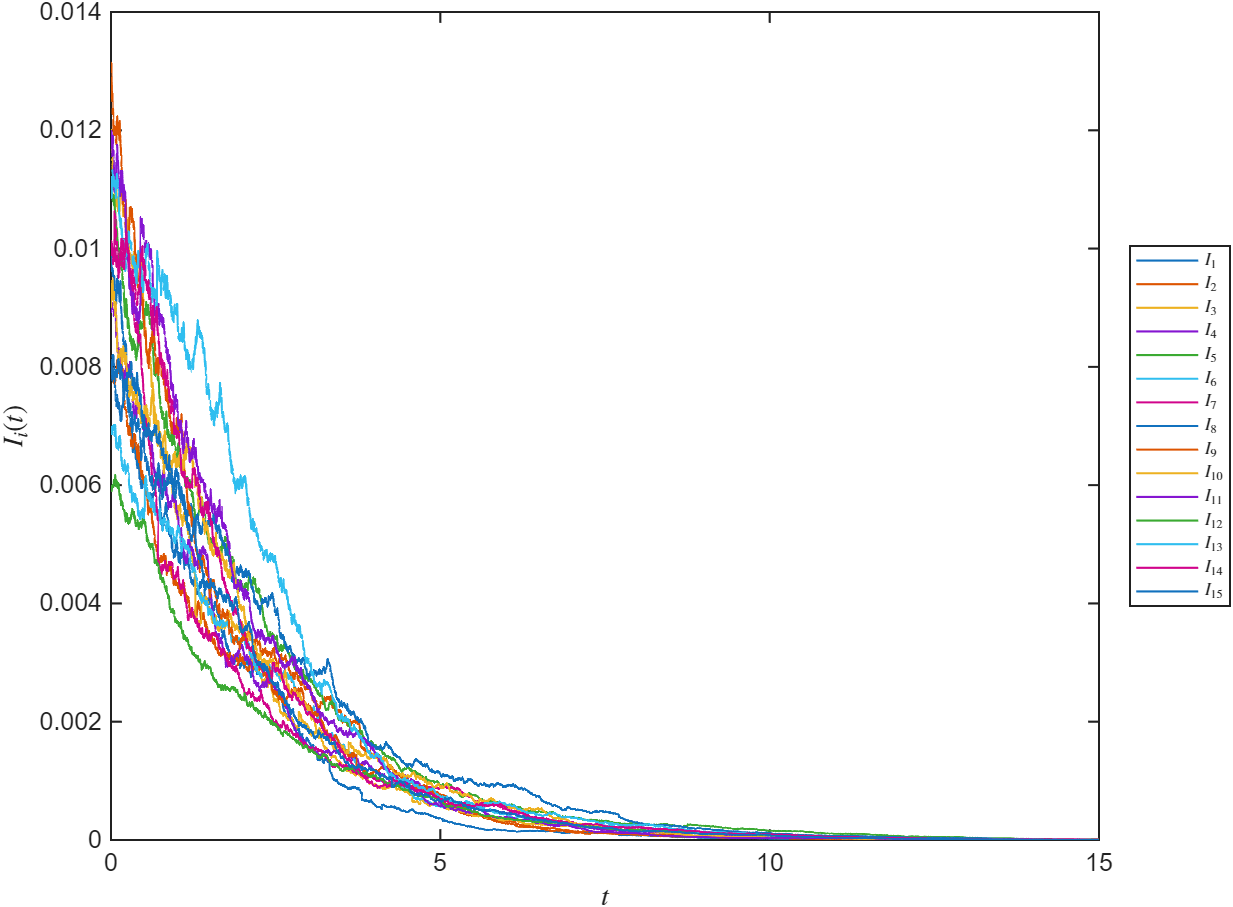}
			\caption{Sample paths of $I_i(t)$}
		\end{subfigure}
		\begin{subfigure}{0.32\textwidth}
			\centering
			\includegraphics[width=\textwidth]{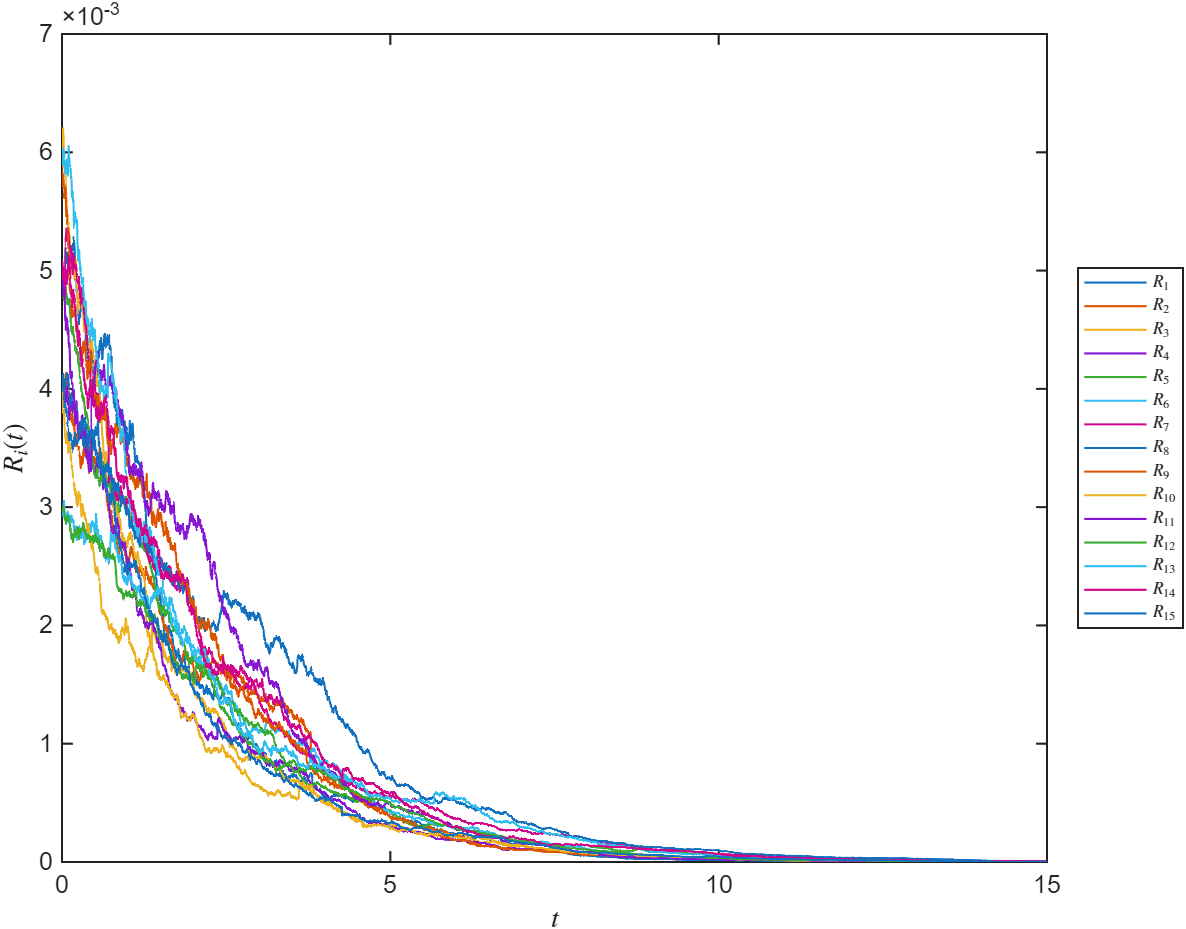}
			\caption{Sample paths of $R_i(t)$}
		\end{subfigure}
		
		\caption{Numerical simulations of the sample paths.}
		\label{fig:pthlujing}
	\end{figure}

	For $p=2,4,6$, let
	\[
	M_i^{(p)}
	=
	(1+m_i)^{p-2}m_i^2,
	\]
	and define
	\[
	\xi_i^{(p)}
	=
	p\mu_i
	-(p-1)(\delta_i+\gamma_i)
	-(p+1)\sum_{j=1}^{15}L_j\bar S_i\beta_{ij}
	-
	\frac{p(p-1)}{2}
	\left(
	M_i^{(p)}\bar{\nu}_i
	+\sigma_{1i}^2
	+\sigma_{2i}^2
	+\sigma_{3i}^2
	\right).
	\]
	For the selected parameter values, direct calculation gives
	\[
	\max_{1\leq i\leq15}m_i=0.1998<1,
	\]
	and
	\[
	\min_{1\leq i\leq15}\xi_i^{(2)}=0.3985>0,
	\qquad
	\min_{1\leq i\leq15}\xi_i^{(4)}=0.4989>0,
	\qquad
	\min_{1\leq i\leq15}\xi_i^{(6)}=0.0693>0.
	\]
	Moreover, the weighted digraph $(\mathcal{G},A)$ is strongly connected.
	Hence, the corresponding conditions of Theorem 3.2 are satisfied for
	$p=2,4$, and $6$.
	Under the above parameter settings, the corresponding sample paths of
	$S_i(t)$, $I_i(t)$, and $R_i(t)$, $i=1,2,\ldots,15$, are presented in
	Figures~\ref{fig:pthlujing}.
	
	\FloatBarrier
	
	To further illustrate the $p$th-moment exponential stability,
	the Monte Carlo method is employed to estimate the corresponding
	$p$th moments for $p=2,4$, and $6$.
	
	\begin{figure}[htbp]
		\centering
		
		\begin{subfigure}{0.32\textwidth}
			\centering
			\includegraphics[width=\textwidth]{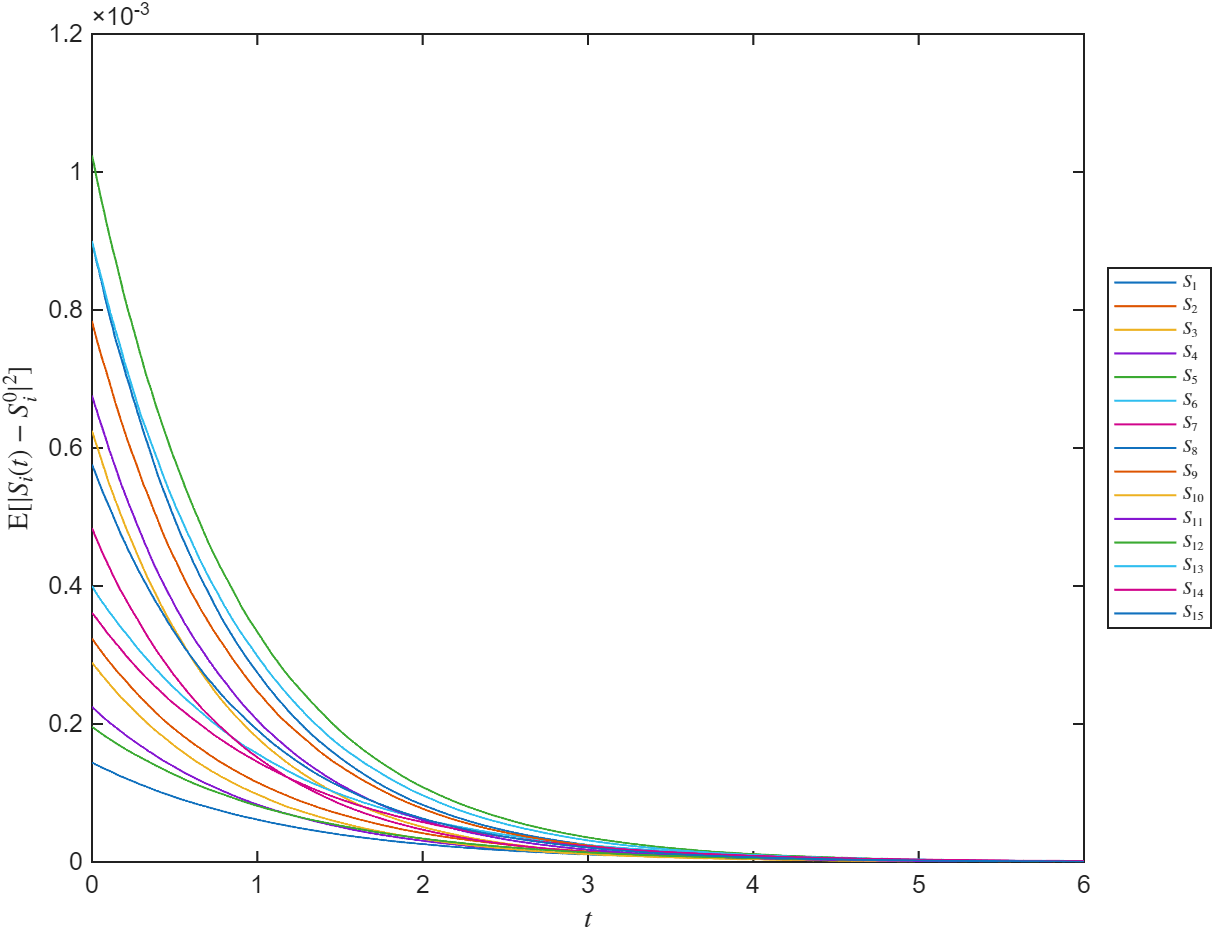}
			\caption{Second moment of $S_i(t)-S_i^0$}
		\end{subfigure}
		\begin{subfigure}{0.32\textwidth}
			\centering
			\includegraphics[width=\textwidth]{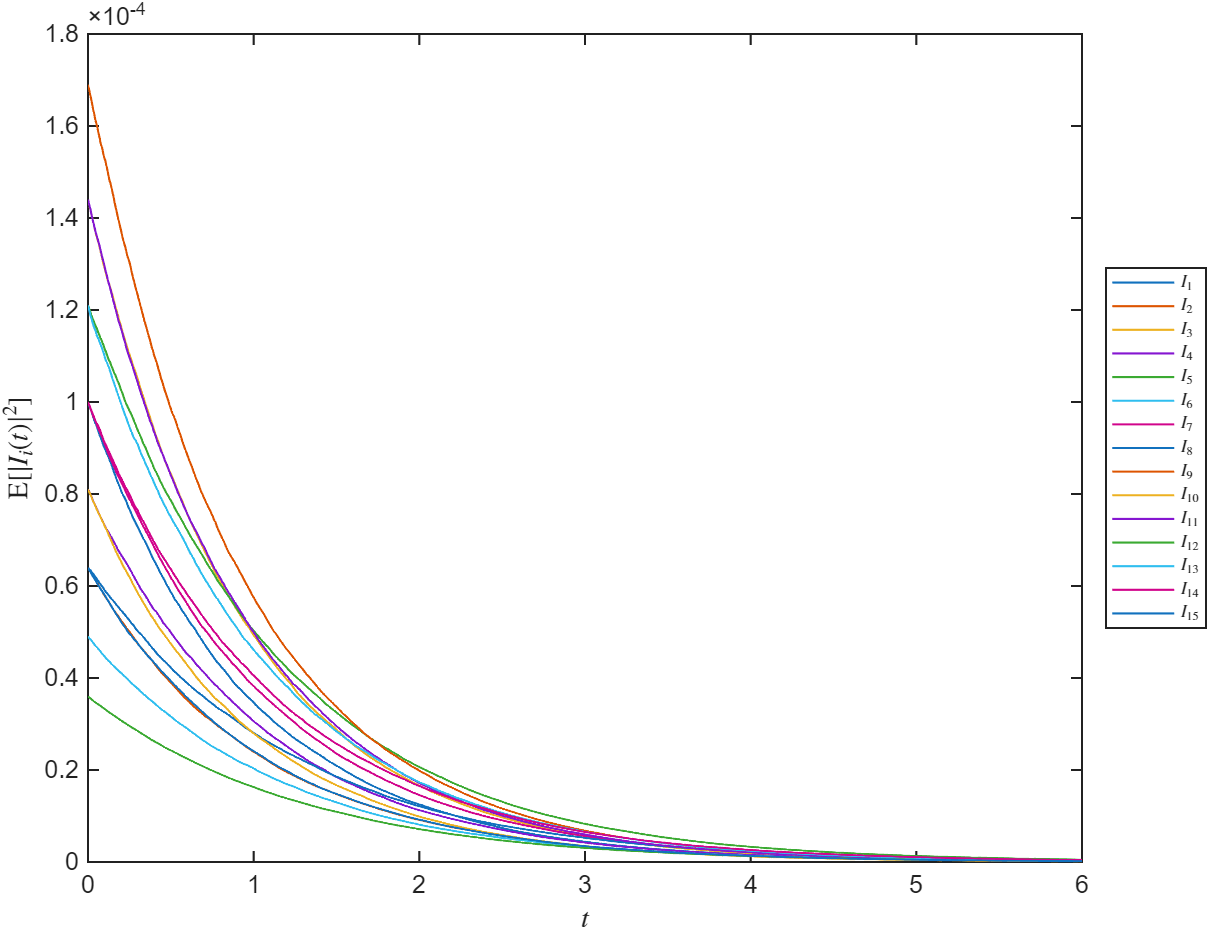}
			\caption{Second moment of $I_i(t)$}
		\end{subfigure}
		\begin{subfigure}{0.32\textwidth}
			\centering
			\includegraphics[width=\textwidth]{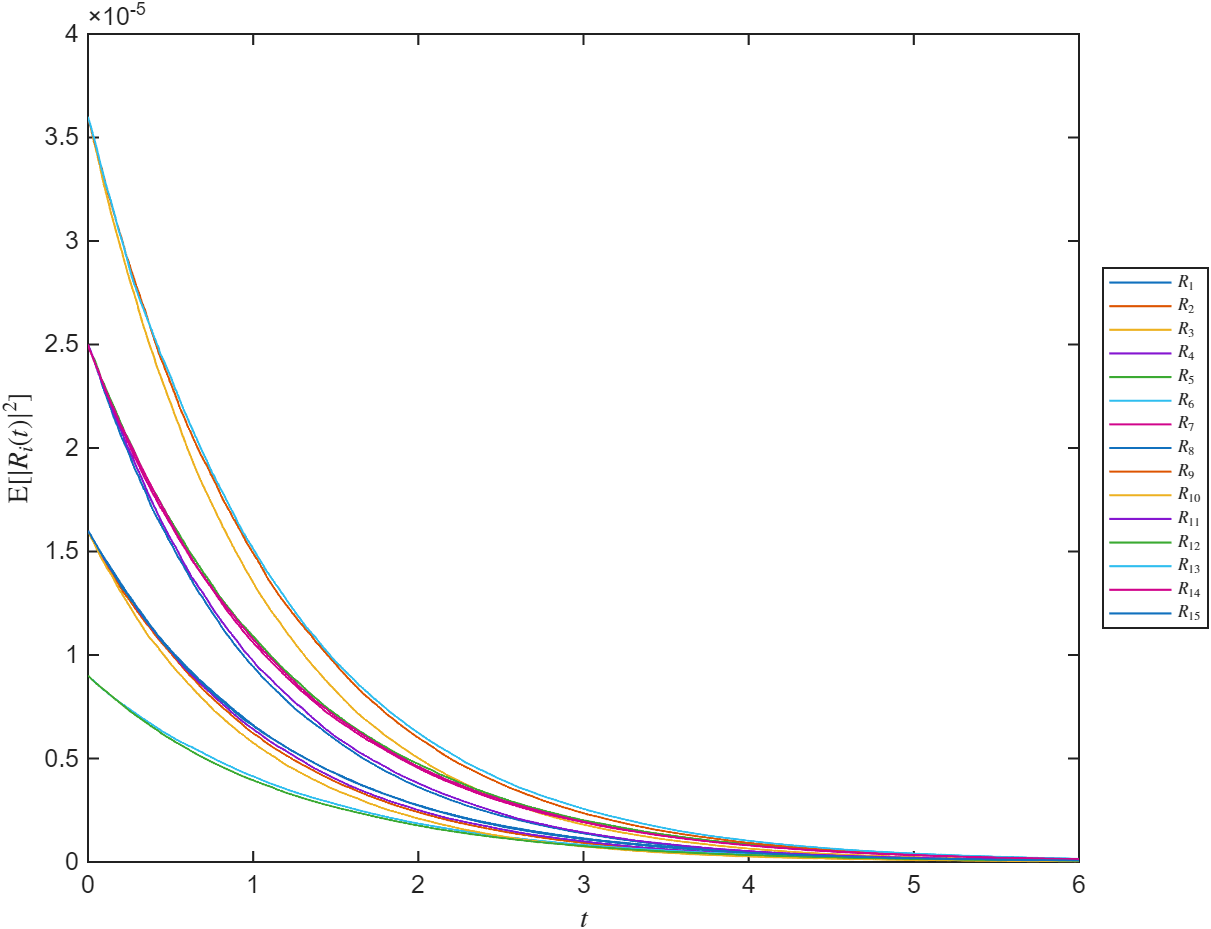}
			\caption{Second moment of $R_i(t)$}
		\end{subfigure}
		
		\caption{the second moments.}
		\label{fig:2th}
	\end{figure}
	
	\FloatBarrier
	
	\begin{figure}[htbp]
		\centering
		
		\begin{subfigure}{0.32\textwidth}
			\centering
			\includegraphics[width=\textwidth]{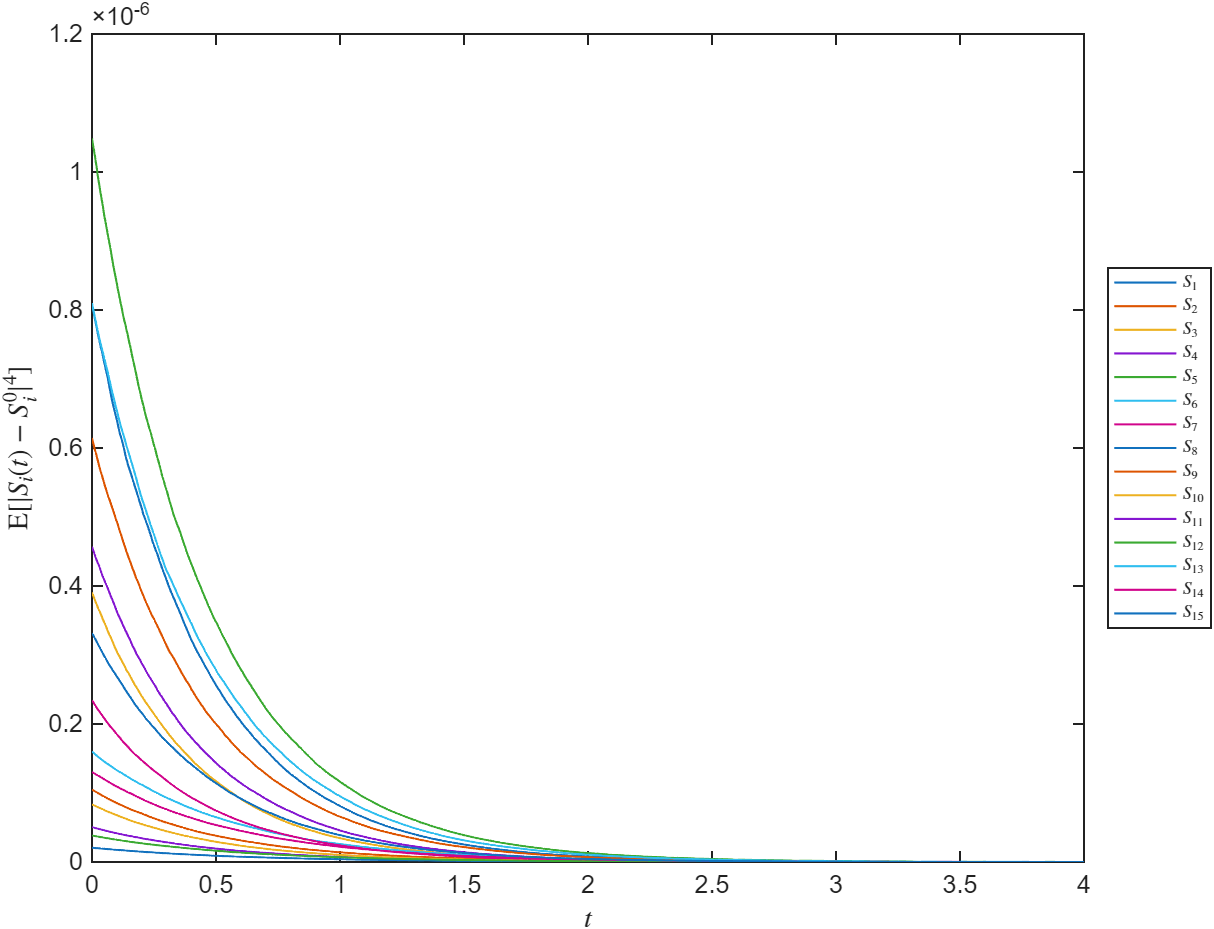}
			\caption{Fourth moment of $S_i(t)-S_i^0$}
		\end{subfigure}
		\begin{subfigure}{0.32\textwidth}
			\centering
			\includegraphics[width=\textwidth]{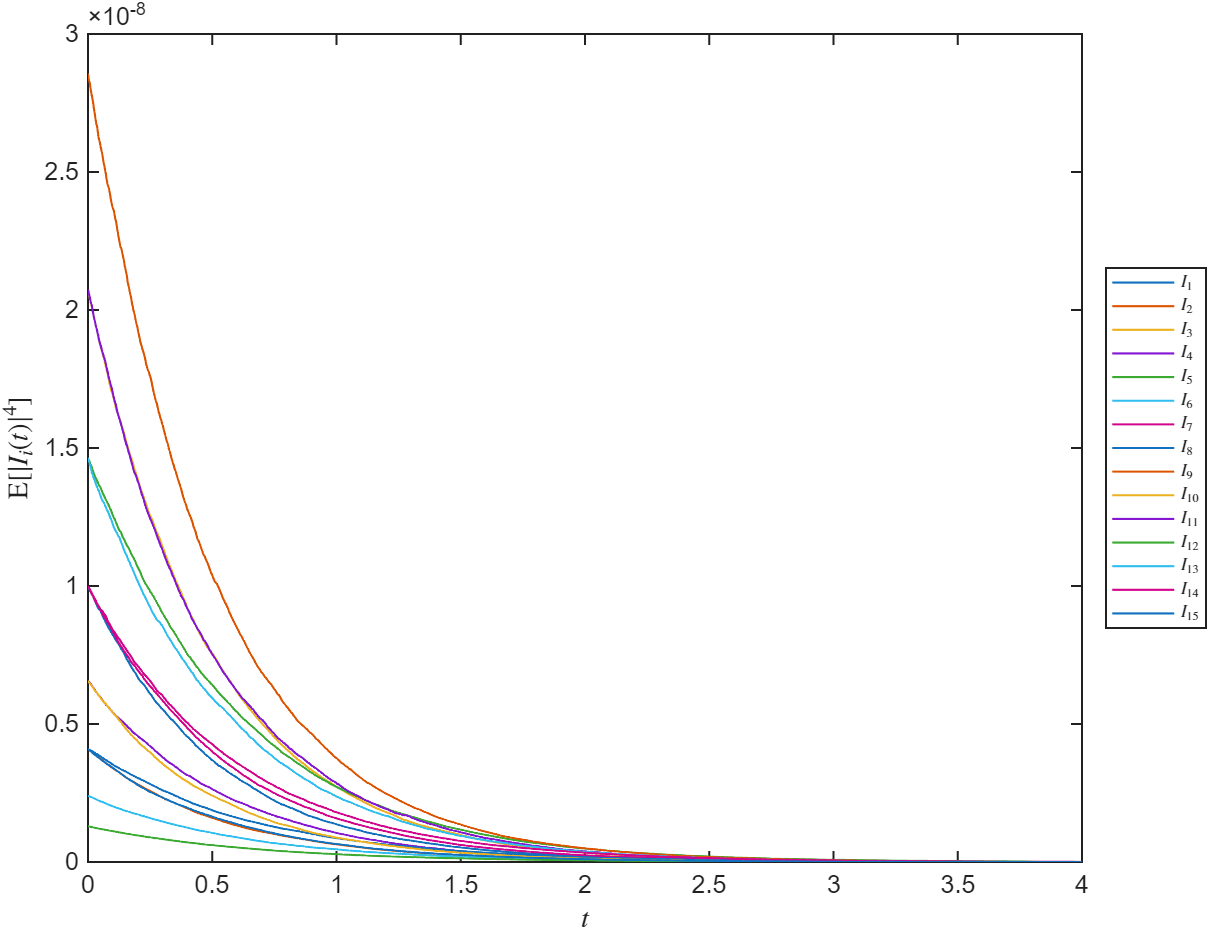}
			\caption{Fourth moment of $I_i(t)$}
		\end{subfigure}
		\begin{subfigure}{0.32\textwidth}
			\centering
			\includegraphics[width=\textwidth]{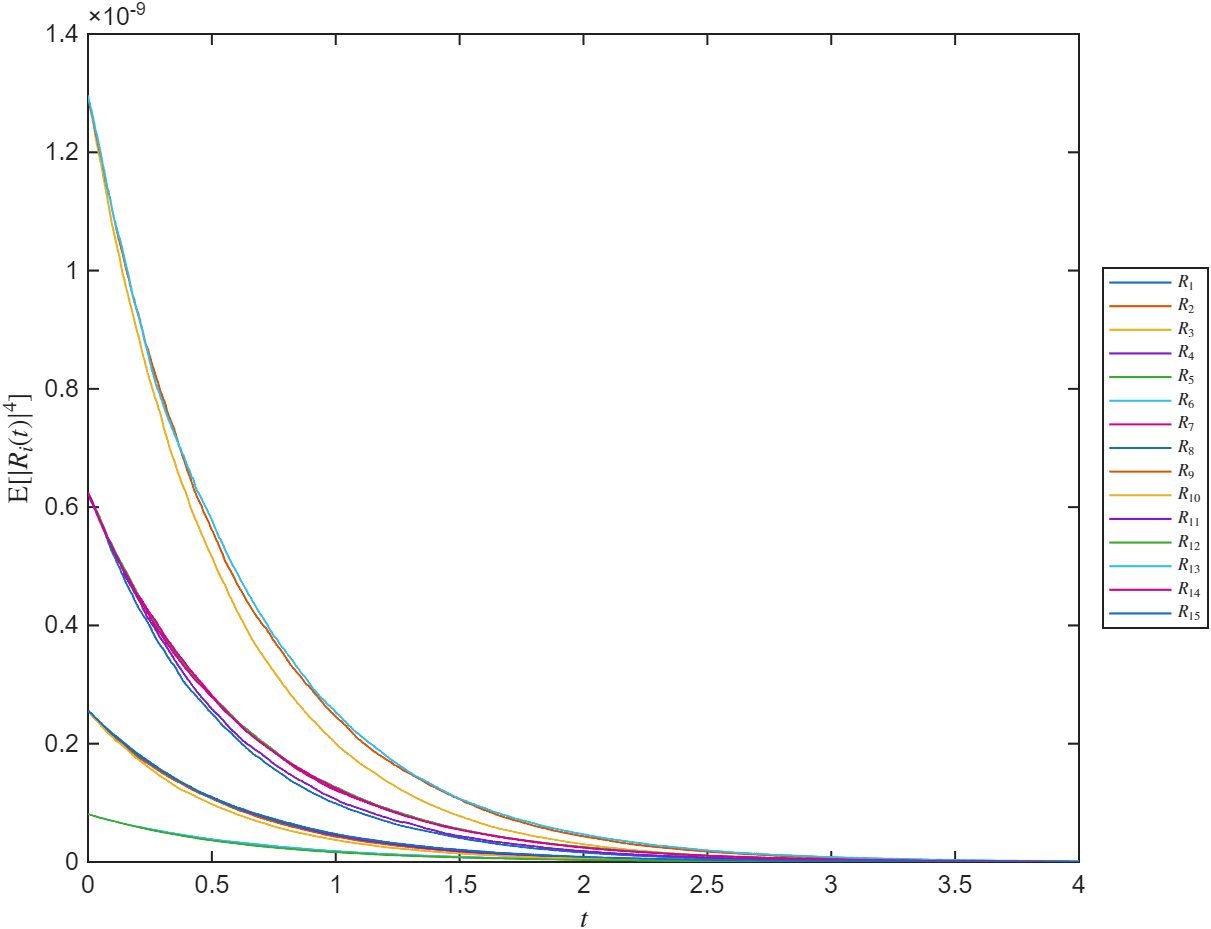}
			\caption{Fourth moment of $R_i(t)$}
		\end{subfigure}
		
		\caption{the fourth moments.}
		\label{fig:4th}
	\end{figure}
	
	\FloatBarrier
	
	\begin{figure}[htbp]
		\centering
		
		\begin{subfigure}{0.32\textwidth}
			\centering
			\includegraphics[width=\textwidth]{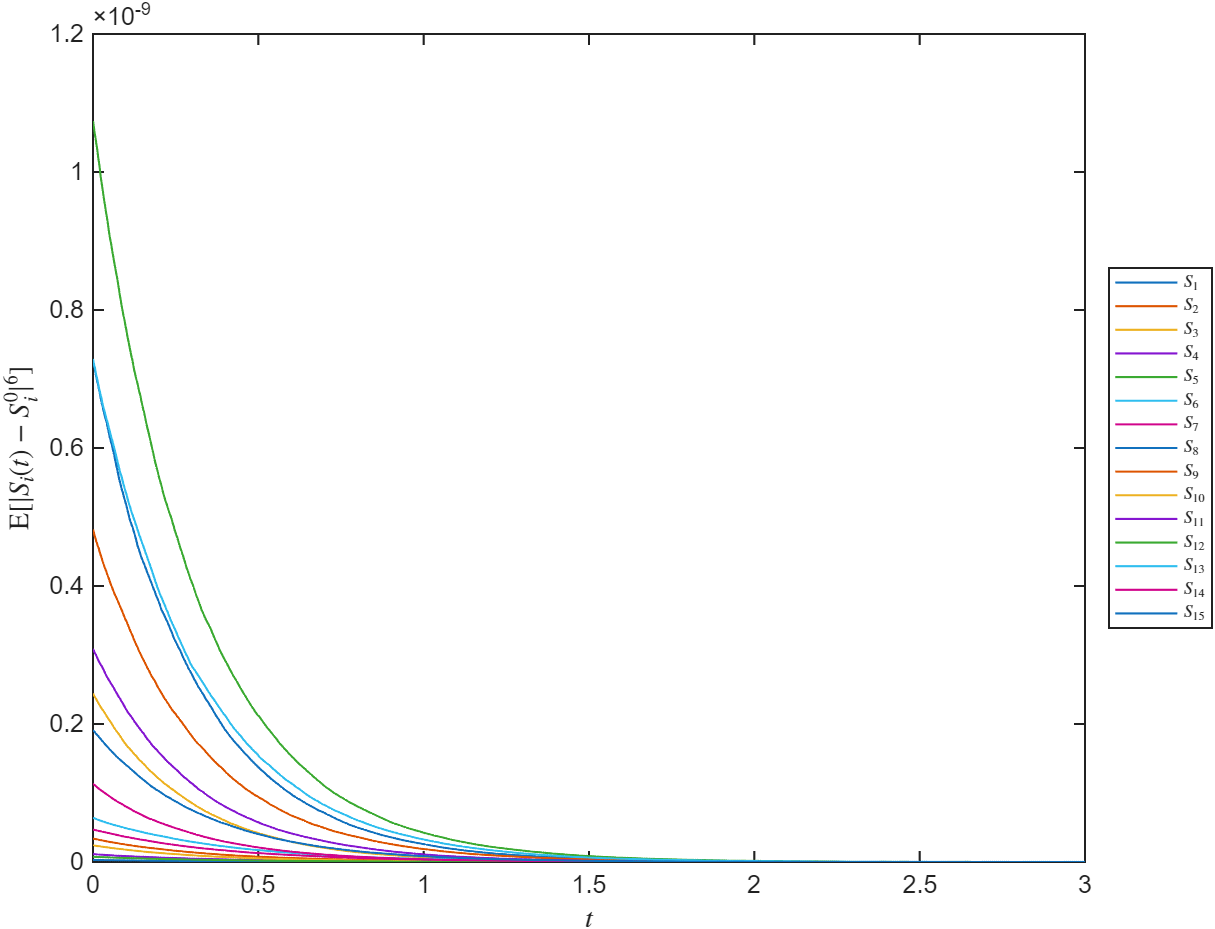}
			\caption{Sixth moment of $S_i(t)-S_i^0$}
		\end{subfigure}
		\begin{subfigure}{0.32\textwidth}
			\centering
			\includegraphics[width=\textwidth]{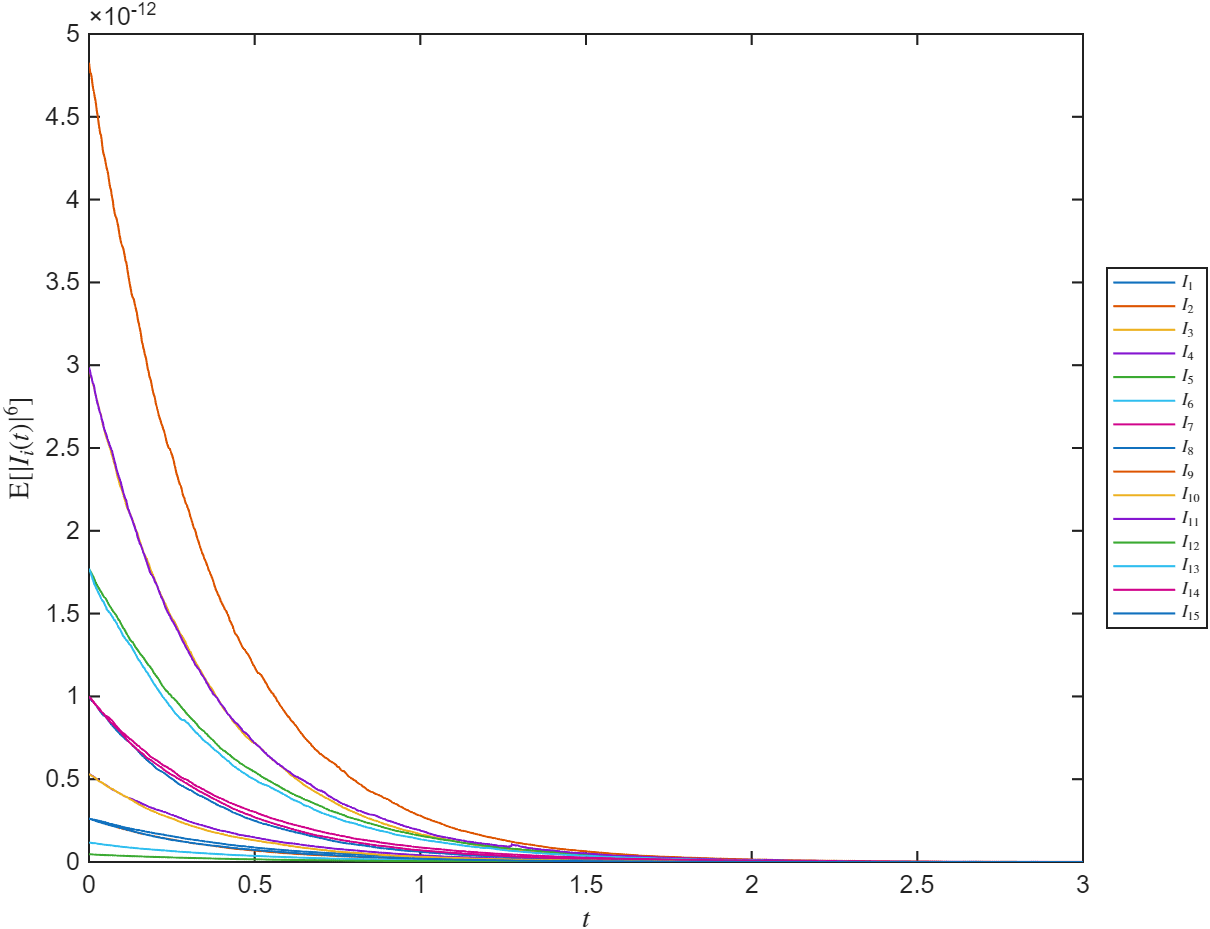}
			\caption{Sixth moment of $I_i(t)$}
		\end{subfigure}
		\begin{subfigure}{0.32\textwidth}
			\centering
			\includegraphics[width=\textwidth]{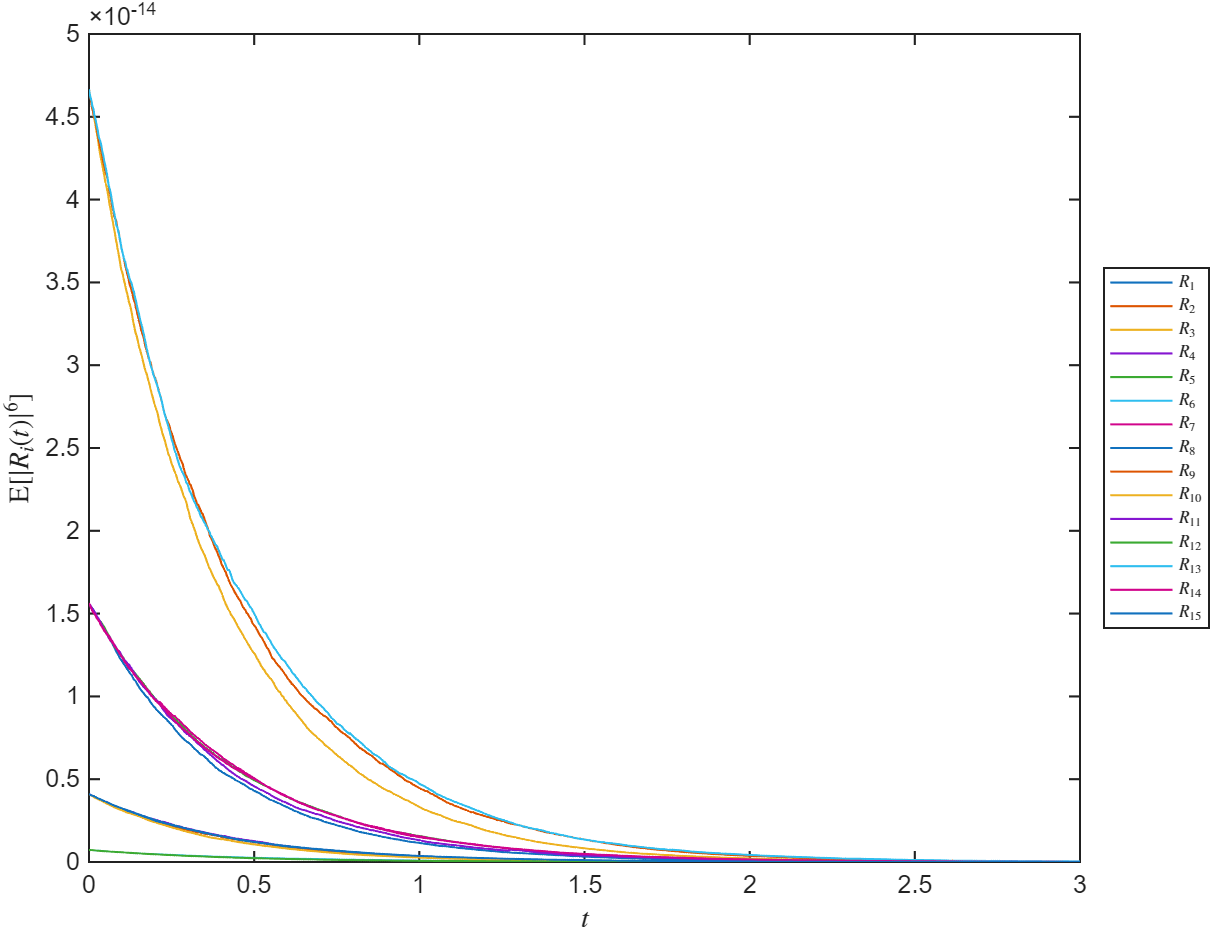}
			\caption{Sixth moment of $R_i(t)$}
		\end{subfigure}
		
		\caption{the sixth moments.}
		\label{fig:6th}
	\end{figure}
	
	\FloatBarrier
	
	The numerical results show that, although the system states exhibit
	stochastic fluctuations under the effects of Brownian motion and
	L\'evy jumps, the corresponding estimates of the second,
	fourth, and sixth moments gradually decay to zero. Thus, the numerical
	simulations are consistent with the $p$th-moment exponential stability
	of the disease-free equilibrium $E_0$ established in Theorem 3.2.


	\section{Conclusion}
	This paper investigates a stochastic coupled SIRI epidemic model on
	complex networks with nonlinear incidence functions, Brownian motion,
	and L\'evy jump noise. The model describes the interactions among
	different population groups under continuous and jump-type stochastic
	perturbations.
	
	By combining graph theory and suitable Lyapunov functions, sufficient
	conditions are established for the stochastic stability and the
	$p$th-moment exponential stability of the disease-free equilibrium. These results characterize the stability
	properties of the disease-free equilibrium under the combined effects
	of network coupling and stochastic perturbations.
	
	Finally, numerical simulations are presented under parameter settings
	satisfying the theoretical conditions. The numerical results are
	consistent with the stochastic stability and $p$th-moment exponential
	stability results obtained in the theoretical analysis.



\begin{thebibliography}{40}

\bibitem{CC-2002} C. Castillo-Chavez, S. Blower, P. Van den Driessche, D. Kirsschen, and A. Yakubu, Mathematical approaches for emerging and reemerging infectious diseases: Models, Methods and Theory, Springer, New York, 2002.

\bibitem{CS-2004} C. Castillo-Chavez and B. Song, Dynamical models of tuberculosis and their applications, Math. Biosci. Eng., 1 (2004), 361--404.

\bibitem{KM-1927} W. O. Kermack and A. G. McKendrick, A contribution to the mathematical theory of epidemics, Proc. R. Soc. A, 115(772) (1927), 700--721.

\bibitem{AM-1979} R. M. Anderson and R. M. May, Population biology of infectious diseases, part I, Nature, 280 (1979), 361--367.

\bibitem{OTS-1988} L. F. Olsen, G. L. Truty, and W. M. Schaffer, Oscillations and chaos in epidemics: a nonlinear dynamic study of six childhood diseases in Copenhagen, Denmark, Theoret. Population Biol., 33 (1988), 344--370.

\bibitem{DGM-2007} N. Dalal, D. Greenhalgh, and X. Mao, A stochastic model of AIDS and condom use, J. Math. Anal. Appl., 325(1) (2007), 36--53.

\bibitem{CCM-2019} S. Cai, Y. Cai, and X. Mao, A stochastic differential equation SIS epidemic model with two correlated Brownian motions, Nonlinear Dyn., 97(4) (2019), 2175--2187.

\bibitem{LOK-2019} A. Lahrouz, L. Omari, and D. Kiouach, Global analysis of a deterministic and stochastic nonlinear SIRS epidemic model, Nonlinear Anal. Model. Control, 16(1) (2019), 59--76.

\bibitem{TBV-2005} E. Tornatore, S. M. Buccellato, and P. Vetro, Stability of a stochastic SIR system, Physica A, 354 (2005), 111--126.

\bibitem{LYZ-2011} B. Li, S. Yuan, and W. G. Zhang, Analysis on an epidemic model with a ratio-dependent nonlinear incidence rate, Int. J. Biomath., 4(2) (2011), 227--239.

\bibitem{LWL-2015} L. Liu, J. Wang, and X. Liu, Global stability of an SEIR epidemic model with age-dependent latency and relapse, Nonlinear Anal. Real World Appl., 24(1) (2015), 18--35.

\bibitem{DZ-2007} P. Van den Driessche and X. Zou, Modeling relapse in infectious diseases, Math. Biosci., 207 (2007), 89--103.

\bibitem{WLP-2016} L. Wang, Y. Li, and L. Pang, Dynamics analysis of an epidemiological model with media impact and two delays, Math. Probl. Eng., (2016), 1--9.

\bibitem{Xu-2014} R. Xu, Global dynamics of an SEIRI epidemiological model with time delay, Appl. Math. Comput., 232(1) (2014), 436--444.

\bibitem{Tudor-1990} D. Tudor, A deterministic model for herpes infections in human and animal populations, SIAM Rev., 32(1) (1990), 136--139.

\bibitem{SG-1990} G. Smith and B. T. Grenfell, Population biology of pseudorabies in swine, Am. J. Vet. Res., 51(1) (1990), 148--155.

\bibitem{Blower-2004} S. Blower, Modelling the genital herpes epidemic, Herpes: the Journal of the IHMF, 11(3) (2004), 138--146.

\bibitem{Vargas-2013} C. Vargas-De-Le\'on, On the global stability of infectious disease models with relapse, Abstr. Appl. Anal., 9 (2013), 50--61.

\bibitem{MW-1997} H. N. Moreira and Y. Wang, Global stability in an SIRI model, SIAM Rev., 39 (1997), 496--502.

\bibitem{EHK-2025} M. Esseroukh, B. Harchaoui, B. El Khatib, K. El Bakkioui, S. Aznague, A. Lahrouz, and A. Settati, Logistic growth and relapse in the stochastic dynamics of SIRI epidemics, Appl. Math. Inf. Sci., 19(4) (2025), 739--750.

\bibitem{ESL-2024} A. El Haitami, A. Settati, A. Lahrouz, M. El Idrissi, and M. El Merzguioui, A stochastic switched SIRI epidemic model integrating nonlinear relapse phenomena, Int. J. Dyn. Control, 12 (2024), 1287--1301.

\bibitem{HBS-2024} B. Harchaoui, S. Boutouil, A. Settati, A. Lahrouz, M. El Idrissi, and M. El Jarroudi, Stochastic SIRI epidemic model with global incidence rate and relapse, Int. J. Appl. Comput. Math., 10(6) (2024), 179.

\bibitem{AEB-2023} S. Aznague, M. El Idrissi, A. Brahim, B. Harchaoui, S. Boutouil, A. Settati, A. Lahrouz, M. El Merzguioui, and J. El Amrani, A probabilistic SIRI epidemic model incorporating incidence capping and logistic population expansion, Appl. Math. Inf. Sci., 17(5) (2023), 773--789.

\bibitem{LZJH-2023} W. Li, Y. Zhang, J. Ji, and L. Huang, Dynamics of a diffusion epidemic SIRI system in heterogeneous environment, Z. Angew. Math. Phys., 74(3) (2023), 104.

\bibitem{LY-2017} Q. Lei and Z. Yang, Dynamical behaviors of a stochastic SIRI epidemic model, Appl. Anal., 96(16) (2017), 2758--2770.

\bibitem{BECP-2018} B. Berrhazi, M. El Fatini, T. Caraballo, and R. Pettersson, A stochastic SIRI epidemic model with L\'evy noise, Discrete Contin. Dyn. Syst. Ser. B, 23(6) (2018), 2415--2431.

\bibitem{LY-1976} A. Lajmanovich and J. A. Yorke, A deterministic model for gonorrhea in a nonhomogeneous population, Math. Biosci., 28(3--4) (1976), 221--236.

\bibitem{Hethcote-1978} H. W. Hethcote, An immunization model for a heterogeneous population, Theor. Popul. Biol., 14(3) (1978), 338--349.

\bibitem{LS-2010} M. Y. Li and Z. Shuai, Global-stability problem for coupled systems of differential equations on networks, J. Differ. Equations, 248(1) (2010), 1--20.

\bibitem{Sun-2010} R. Sun, Global stability of the endemic equilibrium of multigroup SIR models with nonlinear incidence, Comput. Math. Appl., 60(8) (2010), 2286--2291.

\bibitem{SS-2011} R. Sun and J. Shi, Global stability of multigroup epidemic model with group mixing and nonlinear incidence rates, Appl. Math. Comput., 218(2) (2011), 280--286.

\bibitem{SFW-2012} H. Shu, D. Fan, and J. Wei, Global stability of multi-group SEIR epidemic models with distributed delays and nonlinear transmission, Nonlinear Anal. Real World Appl., 13(4) (2012), 1581--1592.

\bibitem{MK-2014} Y. Muroya and T. Kuniya, Global stability of a multi-group SIS epidemic model for population migration, Discrete Contin. Dyn. Syst. Ser. B, 19(4) (2014), 1105--1118.

\bibitem{MKE-2015} Y. Muroya, T. Kuniya, and Y. Enatsu, Global stability of a delayed multi-group SIRS epidemic model with nonlinear incidence rates and relapse of infection, Discrete Contin. Dyn. Syst. Ser. B, 20(9) (2015), 3057--3091.

\bibitem{YJS-2009} J. Yu, D. Jiang, and N. Shi, Global stability of two-group SIR model with random perturbation, J. Math. Anal. Appl., 360(1) (2009), 235--244.

\bibitem{JJS-2011} C. Ji, D. Jiang, and N. Shi, Multigroup SIR epidemic model with stochastic perturbation, Phys. A, 390(10) (2011), 1747--1762.

\bibitem{JJYS-2012} C. Ji, D. Jiang, Q. Yang, and N. Shi, Dynamics of a multigroup SIR epidemic model with stochastic perturbation, Automatica, 48(1) (2012), 121--131.

\bibitem{ZD-2014} X. Zhong and F. Deng, Dynamics of a stochastic multigroup SEIR epidemic model, J. Appl. Math., 2014 (2014), 1--9.

\bibitem{Fu-2015} J. Fu, Q. Han, Y. Lin, and D. Jiang, Asymptotic behavior of a multigroup SIS epidemic model with stochastic perturbation, Adv. Differ. Equ., 2015(1) (2015), 1--9.

\bibitem{Sun2026} D. Sun and Y. Guo, Asymptotic behavior and numerical simulation of a stochastic multi-group SEIR epidemic model with infinite distributed delays, AIMS Math., 11(5) (2026), 13412--13448.

\bibitem{Chen2026} T. Chen, G. Liu, and X. Jing, Quasi-stationary distribution and time to extinction for stochastic SIRS models on networks, Adv. Contin. Discrete Models, 2026 (2026), 33.

\bibitem{ZY-2021} Z. Zhang and Z. Yang, The qualitative analysis of multigroup SIRI model with stochastic perturbations, Journal of Chongqing Normal University (Natural Science), 38(5) (2021), 66--72.

\bibitem{Oksendal-2005} B. {\O}ksendal and A. Sulem, Applied stochastic control of jump diffusions, springer-Verlag, Berlin Heidelberg, 2005.

\bibitem{ZLW-2015} C. Zhang, W. Li, and K. Wang, Graph theory-based approach for stability analysis of stochastic coupled systems with l\'evy noise on networks, IEEE Trans. Neural Netw. Learn. Syst., 26(8) (2015), 1698--1709.

















\end{thebibliography}
\end{document}